\documentclass[12pt,a4paper]{article}

\usepackage[T1]{fontenc}
\usepackage[utf8]{inputenc}
\usepackage[a4paper,margin=1in]{geometry}
\usepackage{microtype}
\usepackage{parskip}
\usepackage{enumitem}
\usepackage{lmodern}
\usepackage{xcolor}
\usepackage{tikz,graphicx}
\usetikzlibrary{arrows.meta}
\usepackage[font=small,labelfont=bf,textfont=it,
format=hang,margin=12pt,skip=8pt]{caption}

\usepackage{amsmath,amssymb,amsfonts,amsthm,mathtools}
\numberwithin{equation}{section}
\newtagform{blacknumbers}{\normalcolor(}{)}
\usetagform{blacknumbers}
\usepackage{mathrsfs}
\usepackage{bm}

\usepackage{cite}
\usepackage[colorlinks=true,linkcolor=blue,citecolor=blue,urlcolor=blue]{hyperref}

\newtheorem{introtheorem}{Theorem}

\newtheorem{introcorollary}{Corollary}

\newtheorem{introlemma}{Lemma}

\newtheorem{theorem}{Theorem}[section]
\newtheorem{lemma}[theorem]{Lemma}
\newtheorem{lem}[theorem]{Lemma}
\newtheorem{proposition}[theorem]{Proposition}
\newtheorem{corollary}[theorem]{Corollary}

\theoremstyle{definition}
\newtheorem{definition}[theorem]{Definition}

\theoremstyle{remark}
\newtheorem{remark}[theorem]{Remark}

\newcommand{\ip}[2]{\left\langle #1,#2\right\rangle}
\newcommand{\R}{\mathbb{R}}

\newcommand{\Sp}{\mathbb{S}}
\newcommand{\A}{\mathcal{A}}

\newcommand{\K}{\mathcal{K}}

\newcommand{\pair}[2]{\langle #1,#2\rangle}
\newcommand{\MVal}{\mathbf{MVal}}
\newcommand{\Val}{\mathbf{Val}}

\DeclareMathOperator{\tr}{tr}

\DeclareMathOperator{\supp}{supp}

\newcommand{\norm}[1]{\left\lVert#1\right\rVert}

\newcommand{\eps}{\varepsilon}

\title{Convexity and Area Measures}

\author{
	Leo Brauner
	\and
	Oscar Ortega-Moreno
}

\begin{document}
	\maketitle
	\begin{abstract}
		We investigate under what conditions the spherical
		convolution of an area measure with a zonal function
		yields a support function for every convex body.
		We establish a sufficient condition in terms of two
		differential inequalities that depend on the order
		of the area measure. We show that these inequalities
		also characterize monotonicity and weak monotonicity
		in valuation theory, leading to a Hadwiger-type
		classification of continuous, translation invariant,
		and rotation equivariant Minkowski valuations
		satisfying either of these properties. In the monotone
		case, we obtain a geometric representation in terms
		of mixed volumes and intrinsic volumes of projections.
		For surface area measures, our convexity criterion
		is also necessary, whereas for every lower positive
		order we show that necessity fails even for quadratic
		generating profiles.
	\end{abstract}
	
	\section*{Introduction}
	
	The area measures of a convex body encode its geometry
	in terms of outer normal directions. A classical way
	of extracting geometric information from these measures
	is to integrate suitable functions against them. In
	many important instances, this procedure gives rise
	to the support function of another convex body, the
	projection body being a prominent example.
	

    The question of which integrands yield a support function, depending on the order of the
	area measure, lies at the heart of this article.
	We establish a convexity criterion for spherical
	convolutions with area measures and show that the
	differential inequalities underlying this criterion
	also characterize monotonicity and weak monotonicity
	in valuation theory. This leads to a Hadwiger-type classification of
	monotone and weakly monotone Minkowski valuations,
	as well as a geometric representation of monotone
	Minkowski valuations in terms of mixed volumes and
	intrinsic volumes of projections.
	
	\subsection*{The convexity problem}
	
	Throughout this article, we assume that $n\geq3$ and
	denote by $\mathcal{K}^n$ the space of convex bodies,
	that is, nonempty compact convex subsets of $\R^n$.
	
	For a polytope $P\in\mathcal{K}^n$ with nonempty
	interior, the surface area measure $S_{n-1}(P,\cdot)$
	has a particularly simple geometric description.
	Each facet contributes a point mass at its outer unit
	normal, weighted by the $(n-1)$-dimensional volume of
	the facet. More generally, for a convex body
	$K\in\mathcal{K}^n$ with nonempty interior, the surface
	area measure $S_{n-1}(K,\cdot)$ is the pushforward of
	$\mathcal{H}^{n-1}$ restricted to $\partial K$ under
	the almost everywhere defined Gauss map.
	
	The lower-order area measures arise naturally by
	considering the parallel bodies of $K$. Indeed, for
	$K\in\mathcal{K}^n$, we have the polynomial expansion
	\[
	S_{n-1}(K+tB^n,\cdot)
	=\sum_{j=0}^{n-1}\binom{n-1}{j}
	t^{n-1-j}S_j(K,\cdot),
	\qquad t\geq0,
	\]
	where $B^n$ denotes the Euclidean unit ball. The
	coefficient measures $S_j(K,\cdot)$ are called the
	area measures of order $j$ of $K$. For smooth bodies
	with positive curvature, their densities are determined
	by the principal radii of curvature. For polytopes,
	$S_j(K,\cdot)$ combines the $j$-dimensional volumes of
	the faces with the spherical measures of their normal
	cones. For a more detailed treatment, we refer the
	reader to the monographs of Gardner~\cite{Gardner2006}
	and Schneider~\cite{Schneider2014}.
	
	Area measures and their mixed counterparts are central
	to several fundamental questions in convex geometry.
	These include the intermediate Christoffel--Minkowski
	problem~\cite{HuangYangZhang2025MinkowskiProblems},
	Schneider's conjecture on the support of mixed area
	measures~\cite{VanHandelWang2025Monotonicity}, and
	the characterization of equality in the
	Alexandrov--Fenchel inequality~\cite{HugReichert2024Support}.
	
	This article concerns yet another intriguing question
	about these measures, one that has its roots in valuation
	theory and has resisted a complete answer for a couple
	of decades~\cite{Ludwig2005,SchneiderSchuster2006,
		Schuster2007Convolutions,ParapatitsSchuster2012Steiner,
		ParapatitsWannerer2013Klain,Dorrek2017Endomorphisms,
		SchusterWannerer2018Generalized}.
	In the language of spherical convolutions, it can be
	formulated as follows:
	
	\begin{quote}
		Given an area measure and a zonal function, under
		what conditions does their spherical convolution
		yield a support function?
	\end{quote}
	
	To make this question precise, let us recall what we
	mean by a spherical convolution product in this particular
	setting. Let $f$ be a continuous zonal function on
	$\Sp^{n-1}$ with pole $e_n$ and profile $\bar f$, so
	that $f(v)=\bar f(\ip{e_n}{v})$. To evaluate the spherical
	convolution of $S_j(K,\cdot)$ with $f$ in a direction
	$u$, we rotate $f$ so that its pole is $u$ and integrate
	the rotated function against the area measure. This gives
	\[
	(S_j(K,\cdot)\ast f)(u)
	=\int_{\Sp^{n-1}}\bar f(\ip{u}{v})\,dS_j(K,v),
	\qquad u\in\Sp^{n-1}.
	\]
	Thus, for a fixed order $1\leq j\leq n-1$, we seek
	conditions on the zonal function $f$, or equivalently
	on its profile $\bar f$, that guarantee that
	$S_j(K,\cdot)\ast f$ is a support function for every
	convex body $K\in\mathcal{K}^n$.
	
	Clearly, if $f$ is itself a support function, then so
	is its convolution with any finite positive Borel
	measure on $\Sp^{n-1}$, since positive linear
	combinations of support functions are again support
	functions. Conversely, by considering a point mass at
	$e_n$, we see that this condition is also necessary
	if we allow arbitrary finite positive Borel measures.
	The situation changes considerably when we restrict
	ourselves to area measures of convex bodies.
	
	Our first main result provides sufficient conditions
	for convexity in terms of two differential inequalities
	satisfied by the generating profile. To state it, we
	introduce two one-dimensional differential operators.
	For a smooth profile $\bar f$, $k\geq2$, and
	$t\in(-1,1)$, we define
	\begin{align*}
		(\A_1\bar f)(t)
		&=\bar f(t)-t\bar f'(t),\\
		(\Box_k\bar f)(t)
		&=\bar f(t)-t\bar f'(t)
		+\frac{1-t^2}{k-1}\bar f''(t).
	\end{align*}
	In particular, we write $\A_2\bar f=\Box_2\bar f$.
	We single out $\A_1$ and $\A_2$ because, for
	$f\in C^2(\Sp^{n-1})$, the values of $\A_1\bar f$
	and $\A_2\bar f$ at $t=\ip{e_n}{u}\in(-1,1)$ give
	the eigenvalues of the Hessian of the $1$-homogeneous
	extension of $f$ at $u$, restricted to the tangent
	space $u^\perp$, with multiplicities $n-2$ and $1$,
	respectively (see~\cite[proof of Lemma~5.3]
	{OrtegaMorenoSchuster2021FixedPoints}). Both are
	nonnegative everywhere precisely when $f$ is a
	support function.
	
	We are now ready to state our first main result.
	
	\begin{introtheorem}\label{thm:smooth-weak-convexity}
		Let $1\leq j\leq n-1$ and let $f\in C^2(\Sp^{n-1})$
		be a zonal function with profile $\bar f$. Suppose
		there exists a constant $c\in\R$ such that, for
		every $t\in(-1,1)$,
		\[
		(\A_1\bar f)(t)\geq ct
		\qquad\text{and}\qquad
		(\Box_{n-j+1}\bar f)(t)\geq ct.
		\]
		Then $S_j(K,\cdot)\ast f$ is the support function
		of a convex body for every $K\in\mathcal{K}^n$.
		For $j=1$, the first inequality may be omitted.
	\end{introtheorem}
	
	To appreciate the content of
	Theorem~\ref{thm:smooth-weak-convexity}, observe that
	\[
	\Box_{n-j+1}
	=\frac{n-j-1}{n-j}\A_1
	+\frac{1}{n-j}\A_2.
	\]
	Thus, for $j<n-1$, even when $c=0$, the hypotheses
	of the theorem allow one of the eigenvalues of the
	spherical Hessian of the generating function to be
	negative. The amount of negativity permitted depends
	on the order of the area measure involved in the
	convolution.
	
	This dependence on the order of the area measure is
	central to our approach. For a polytope, the normal
	cone of a $j$-dimensional face spans an $(n-j)$-dimensional
	subspace. By constructing suitable tangential vector
	fields on the corresponding spherical normal cells,
	we relate the convexity of the convolution to the
	differential inequalities in
	Theorem~\ref{thm:smooth-weak-convexity}. The boundary
	contributions arising from the divergence theorem
	cancel by a balance identity for the conormal vectors
	of adjacent cells, while the linear terms disappear
	upon integration because area measures are centered.
	
	The differential inequalities in
	Theorem~\ref{thm:smooth-weak-convexity} also have a
	natural geometric meaning in valuation theory, as we
	explain next.
	
	\subsection*{Minkowski valuations}
	
	Once a profile $\bar f$ satisfies the conditions of
	Theorem~\ref{thm:smooth-weak-convexity}, the corresponding
	zonal function $f$ defines an operator
	$\Phi:\K^n\to\K^n$ by setting
	\[
	h_{\Phi K}=S_j(K,\cdot)\ast f,
	\]
	where $h_L$ denotes the support function of a convex
	body $L\in\K^n$. This operator inherits the valuation
	property of area measures,
	\[
	\Phi(K\cup L)+\Phi(K\cap L)=\Phi K+\Phi L,
	\]
	whenever $K,L,K\cup L\in\K^n$, where addition on the
	target space is Minkowski addition. An operator satisfying
	this identity is called a \emph{Minkowski valuation}.
	Moreover, $\Phi$ is continuous, translation invariant,
	and commutes with rotations, as a consequence of the
	corresponding properties of area measures. We call $f$
	a \emph{generating function} of $\Phi$.
	
	Monotone and weakly monotone Minkowski valuations will
	play a central role in this paper. We call $\Phi$
	\emph{monotone} if $\Phi K\subseteq\Phi L$ whenever
	$K\subseteq L$. More generally, we call $\Phi$
	\emph{weakly monotone} if, for every inclusion
	$K\subseteq L$, there exists a vector $x\in\R^n$
	such that
	\[
	\Phi K\subseteq\Phi L+x.
	\]
	
	As we show below, the differential inequalities in
	Theorem~\ref{thm:smooth-weak-convexity} characterize
	these properties in terms of the generating profile.
	For smooth generating functions, monotonicity corresponds
	to taking $c=0$, whereas weak monotonicity corresponds
	to the existence of a constant $c\in\R$ for which the
	inequalities hold, with the first inequality omitted
	when $j=1$.
	
	In fact, for $j=1$, Kiderlen characterized weakly
	monotone Minkowski endomorphisms in terms of weakly
	positive generating measures~\cite{Kiderlen2006Endomorphisms}.
	In our notation, this shows that, for smooth kernels,
	the single inequality $(\Box_n\bar f)(t)\geq ct$
	for some $c\in\R$ and every $t\in(-1,1)$ already
	guarantees convexity.
	
	We denote by $\MVal(\R^n)$ the cone of continuous,
	translation invariant, $\operatorname{SO}(n)$-equivariant
	Minkowski valuations from $\K^n$ to itself. For
	$0\leq j\leq n$, let $\MVal_j(\R^n)$ be the subcone
	consisting of valuations homogeneous of degree $j$,
	that is,
	\[
	\Phi(\lambda K)=\lambda^j\Phi K
	\]
	for every $\lambda>0$ and $K\in\K^n$.
	
	Classical examples of such operators are the projection
	body operators $\Pi_j$, whose support functions are
	given by
	\[
	h_{\Pi_j K}(u)=V_j(K|u^\perp),
	\]
	where $V_j$ denotes the $j$th intrinsic volume and
	$K|u^\perp$ the orthogonal projection of $K$ onto
	$u^\perp$. The generalized Cauchy projection formula
	\cite[A.45, p.~408]{Gardner2006} gives a generating
	profile proportional to $|t|$, the profile of the
	support function of the line segment $[-e_n,e_n]$. More generally, as observed above, the support function $f=h_L$ of any convex body of revolution $L$ about $\R e_n$ generates a Minkowski valuation in $\MVal_j(\R^n)$.
	
	The class of generating functions is, however,
	considerably larger than that of support functions
	of convex bodies of revolution. Particularly striking
	examples are provided by the mean section operators
	introduced by Goodey and
	Weil~\cite{GoodeyWeil1992,GoodeyWeil2014}. They showed
	that the support function of a centered mean section
	body can be obtained by convolving the area measure
	of order $j$ with a zonal function whose profile is
	a positive multiple of the Berg function
	$g_{n+1-j}$~\cite[Theorem~4.4]{GoodeyWeil2014}
	(see also~\cite[Section~5.2]{Brauner2024a} for a later
	valuation theoretic proof).
	
	In his solution of the Christoffel problem, Berg
	introduced $g_n$, for $n\geq2$, as the zonal profile
	of a Green function of a second-order differential
	operator on the sphere~\cite{Berg1969}. For $n\geq3$,
	$g_n$ is singular at $t=1$. Thus, for
	$1\leq j\leq n-2$, the generating functions of the
	corresponding mean section operators fail even to be
	continuous, let alone to be support functions. These
	examples also illustrate the need to extend the
	differential inequalities in
	Theorem~\ref{thm:smooth-weak-convexity} beyond the
	smooth setting.
	
	The systematic study of Minkowski valuations is a
	relatively recent development within the theory of
	valuations. It was initiated by Schneider in
	1974~\cite{Schneider1974Endomorphisms}, who introduced
	the notion of Minkowski endomorphisms. A major step
	forward was taken by Ludwig~\cite{Ludwig2002,Ludwig2005},
	whose work on the classification of the projection
	body map sparked renewed interest in the field.
	
	Building on this foundation, numerous authors have
	investigated Minkowski valuations that are compatible
	with affine or volume-preserving maps~\cite{Ludwig2002,
		Ludwig2005,AbardiaBernig2011ComplexProjectionBodies,
		BoroczkyLudwig2019LatticePolytopes}. Such symmetries
	impose strong restrictions, and the convex cone
	describing these operators is often finitely generated
	(see, e.g.,~\cite{Haberl2012,
		SchusterWannerer2012Contravariant,Wannerer2011Equivariant}).
	When only rotational symmetries are assumed, the space
	of admissible Minkowski valuations becomes significantly
	larger, and the associated cone is infinite-dimensional
	\cite{SchusterWannerer2018Generalized}.
	
	Despite this difficulty, substantial progress has been
	made through integral representations. Schuster and
	Wannerer~\cite{SchusterWannerer2018Generalized}
	established a convolution representation in terms of
	area measures and zonal measures, which
	Dorrek~\cite{Dorrek2017Endomorphisms} refined to an
	$L^1$ representation for homogeneous valuations.
	More precisely, for $1\leq j\leq n-1$, every
	$\Phi\in\MVal_j(\R^n)$ admits a unique centered zonal
	generating function $f_\Phi\in L^1(\Sp^{n-1})$ such that
	\begin{equation}\label{eq:MVal_gen_fct}
		h_{\Phi K}=S_j(K,\cdot)\ast f_\Phi,
		\qquad K\in\K^n,
	\end{equation}
	precisely the form of the operators induced by
	Theorem~\ref{thm:smooth-weak-convexity}. Here centered
	means orthogonal to all linear functions. The identity
	is understood in the sense of distributions and, for
	bodies with smooth support functions, agrees with the
	integral representation above.
	
	In~\cite{BraunerOrtega2025MeanSection}, we further
	proved that these generating functions are locally
	Lipschitz outside the poles $\pm e_n$ and have
	integrable spherical gradients. Knoerr~\cite{Knoerr2024Zonal}
	identified the precise function spaces appearing in
	the corresponding representation of real-valued zonal
	valuations. In joint work with Hofst\"atter
	\cite{Brauner2024a}, we obtained an alternative
	representation involving mixed area measures with a
	disk, for which the generating kernel is always
	continuous. This representation also allows us to
	recover Knoerr's results.
	
	Together, these advances provide a detailed description
	of the representation and regularity of generating
	functions, leaving open the general question of which
	kernels ensure convexity.
	
	\subsection*{A Hadwiger theorem for Minkowski valuations}
	
	One of the central results in valuation theory is
	Hadwiger's celebrated characterization theorem, which
	states that every continuous, rigid motion invariant,
	real-valued valuation on $\K^n$ is a linear combination
	of the intrinsic volumes. More precisely, every such
	valuation $\varphi$ admits a unique representation
	\[
	\varphi(K)=\sum_{j=0}^n c_jV_j(K),
	\qquad K\in\K^n,
	\]
	with constants $c_0,\ldots,c_n\in\R$. In particular,
	the space of such valuations is finite-dimensional,
	with precisely one independent valuation in each
	degree of homogeneity.
	
	A natural problem is to obtain an analogous
	characterization of continuous, translation invariant,
	and rotation equivariant Minkowski valuations.
	As discussed above, the cone $\MVal_j(\R^n)$ is already
	infinite-dimensional for $1\leq j\leq n-1$. In view
	of~\eqref{eq:MVal_gen_fct}, it is therefore natural to
	expect that the role of the scalar coefficients in
	Hadwiger's theorem should be taken over by generating
	functions.
	
	There is, however, a further difficulty. While every
	continuous, translation invariant, real-valued valuation
	admits a decomposition into homogeneous components,
	Parapatits and Wannerer~\cite[Corollary~5.3]
	{ParapatitsWannerer2013Klain} showed that a continuous,
	translation invariant Minkowski valuation need not
	decompose into a sum of homogeneous Minkowski valuations.
	Dorrek~\cite[Theorem~1.9]{Dorrek2017Endomorphisms}
	proved that this obstruction persists in $\MVal(\R^n)$.
	
	Our results show that both difficulties can be overcome
	under the assumption of weak monotonicity. Indeed,
	every homogeneous component of a weakly monotone
	Minkowski valuation is itself a weakly monotone
	Minkowski valuation, and the admissible generating
	functions of each component admit an explicit
	characterization by differential inequalities.
	
	The key to this characterization is the connection
	between weak monotonicity and convexity. To illustrate
	this connection, observe that every $\Phi\in\MVal(\R^n)$
	gives rise to a real-valued valuation $\varphi$ by
	setting
	\[
	\varphi(K)=h_{\Phi K}(e_n).
	\]
	By rotation equivariance, $\varphi$ is invariant under
	rotations fixing $e_n$. We call such valuations
	\emph{zonal}. Conversely, given a zonal valuation
	$\varphi$, consider the function
	\[
	u\longmapsto\varphi(R_u^{-1}K),
	\]
	where $R_u\in\operatorname{SO}(n)$ is any rotation
	satisfying $R_ue_n=u$. By zonality, this function is
	independent of the choice of $R_u$.
	
	The question is whether this function is the support
	function of a convex body for every $K\in\K^n$.
	As a consequence of
	Theorem~\ref{thm:smooth-weak-convexity}, we show that
	weak monotonicity of $\varphi$, in a sense made precise
	in Section~\ref{sec:monotonicity}, together with the necessary condition
	$\varphi(\{0\})\geq0$, is sufficient to guarantee this
	property. Moreover, the same conclusion holds for
	every homogeneous component of $\varphi$.
	
	To state our classification theorems, we introduce the
	cones of generating profiles corresponding to monotone
	and weakly monotone Minkowski valuations. We first
	recall the relevant function spaces and specify the
	distributional interpretation of the differential
	inequalities. We use the spaces introduced in
	\cite[Section~2.2]{Knoerr2024Zonal}, with the
	parametrization of~\cite{Brauner2024a}. These spaces
	allow singularities at the poles while controlling the
	behavior of the generating profiles near the endpoints.
	
	We set $\mathscr D^0=C[-1,1]$. For $\alpha>0$, let
	$\mathscr D^\alpha$ be the space of functions
	$\bar f\in C(-1,1)$ such that
	\[
	\lim_{t\to\pm1}(1-t^2)^{\alpha/2}\bar f(t)=0
	\]
	and the limits
	\[
	\lim_{s\to\pm1}\int_0^s
	\bar f(t)(1-t^2)^{\frac{\alpha-2}{2}}\,dt
	\]
	exist and are finite. For a homogeneous component of
	degree $1\leq j\leq n-1$, the relevant parameter will
	be $\alpha=n-j-1$.
	
	Since these profiles need not be differentiable, the
	inequalities defining the generating cones require a
	weak interpretation. Inequalities involving $\A_1$ are
	understood in the sense of distributions on $(-1,1)$.
	For $\bar f\in\mathscr D^\alpha$, we write
	$(\Box_{\alpha+2}\bar f)(t)\geq ct$ on $[-1,1]$ if
	\[
	\int_{-1}^1\bar f(t)(\Box_{\alpha+2}\psi)(t)
	(1-t^2)^{\frac{\alpha-1}{2}}\,dt
	\geq
	c\int_{-1}^1t\psi(t)
	(1-t^2)^{\frac{\alpha-1}{2}}\,dt
	\]
	for every nonnegative $\psi\in C^\infty[-1,1]$.
	This weighted formulation takes into account possible
	contributions concentrated at the endpoints.
	
	We can now introduce the two generating cones.
	For $0\leq\alpha\leq n-2$, let $\mathscr M^\alpha$
	be the cone of profiles $\bar f\in\mathscr D^\alpha$
	satisfying
	\[
	(\Box_{\alpha+2}\bar f)(t)\geq0
	\qquad\text{on }[-1,1].
	\]
	These are the profiles that describe the monotone
	components in our classification.
	
	For weak monotonicity, we replace the zero lower
	bound by a linear function and impose a corresponding
	condition on $\A_1$. More precisely, for
	$0\leq\alpha<n-2$, let $\mathscr W^\alpha$ be the cone
	of profiles $\bar f\in\mathscr D^\alpha$ satisfying,
	for some constant $c\in\R$,
	\[
	(\A_1\bar f)(t)\geq ct,
	\qquad
	(\Box_{\alpha+2}\bar f)(t)\geq ct.
	\]
	The same constant must work in both inequalities for
	a given profile, although it may vary between homogeneous
	components.
	
	The case $\alpha=n-2$ corresponds to degree $j=1$,
	where only the condition involving $\Box_n$ is needed.
	Accordingly, let $\mathscr W^{n-2}$ be the cone of
	profiles $\bar f\in\mathscr D^{n-2}$ satisfying
	\[
	(\Box_n\bar f)(t)\geq ct
	\qquad\text{on }[-1,1]
	\]
	for some $c\in\R$.
	
	Before stating the classification theorems, we clarify
	the meaning of the integrals appearing in their
	representations. Membership in $\mathscr D^{n-j-1}$
	alone does not guarantee absolute convergence against
	area measures. For generating profiles of Minkowski
	valuations, however, additional regularity can be
	obtained.
	
	\begin{introlemma}
		\label{lem:generating-profile-integrability}
		Let $1\leq j\leq n-1$ and $\Phi\in\MVal_j(\R^n)$,
		and let $\bar f\in\mathscr D^{n-j-1}$ be its
		generating profile. Then
		$|\bar f|\in\mathscr D^{n-j-1}$. Moreover,
		there exists a constant $C>0$ such that
		\[
		\int_{\Sp^{n-1}}
		|\bar f(\ip{u}{v})|\,dS_j(K,v)
		\leq C V_j(K)
		\]
		for every $K\in\K^n$ and $u\in\Sp^{n-1}$.
		Consequently,
		\[
		h_{\Phi K}(u)
		=\int_{\Sp^{n-1}}\bar f(\ip{u}{v})\,dS_j(K,v)
		\]
		holds as an ordinary absolutely convergent
		Lebesgue integral.
	\end{introlemma}
	
	We prove this estimate in
	Section~\ref{sec:regularity-generating-function}
	by means of a dimension reduction argument based on
	the pushforward of Minkowski valuations. In particular,
	the integral representations in the classification
	theorems below require no principal-value interpretation.
	
	We can now state our classification theorems. We begin
	with weak monotonicity, which allows the generating
	profiles of the different homogeneous components to be
	chosen independently from the cones introduced above.
	
	\begin{introtheorem}
		\label{thm:hadwiger-classification}
		A map $\Phi:\K^n\to\K^n$ belongs to $\MVal(\R^n)$
		and is weakly monotone if and only if there exist
		constants $a_0,a_n\geq0$ and profiles
		$\bar f_j\in\mathscr W^{n-j-1}$,
		$1\leq j\leq n-1$, such that
		\begin{equation}
			h_{\Phi K}(u)
			=a_0+\sum_{j=1}^{n-1}
			\int_{\Sp^{n-1}}\bar f_j(\ip{u}{v})\,dS_j(K,v)
			+a_nV_n(K)
			\label{eq:hadwiger-representation}
		\end{equation}
		for every $K\in\K^n$ and $u\in\Sp^{n-1}$.
		All integrals are absolutely convergent.
		The constants $a_0,a_n$ are unique, and each
		profile $\bar f_j$ is unique up to addition of
		a linear function $b_jt$.
	\end{introtheorem}
	
	The representation separates the valuation into its
	homogeneous components. The terms of degrees $j=0$
	and $j=n$ correspond to balls centered at the origin,
	while each integral determines a weakly monotone
	element of $\MVal_j(\R^n)$, $1\leq j\leq n-1$.
	Thus, weak monotonicity ensures that every homogeneous
	component takes values in convex bodies.
	
	The analogy with Hadwiger's classical characterization
	theorem becomes particularly transparent when the
	generating profiles are constant. Indeed, recalling
	that
	\[
	S_j(K,\Sp^{n-1})
	=\frac{n\kappa_{n-j}}{\binom{n}{j}}V_j(K),
	\]
	where $\kappa_i$ denotes the volume of the $i$-dimensional
	Euclidean unit ball, we see that in this case
	\eqref{eq:hadwiger-representation} reduces to
	\[
	\Phi K=\left(\sum_{j=0}^n c_jV_j(K)\right)B^n
	\]
	for suitable constants $c_0,\ldots,c_n\geq0$.
	Thus, Theorem~\ref{thm:hadwiger-classification}
	replaces the nonnegative coefficients in this
	ball-valued representation by explicitly described
	cones of generating profiles.
	
	In degree $j=n-1$, corresponding to codegree one,
	weak monotonicity is automatic. This follows from
	mixed volume symmetry and the criterion for containment
	up to translation in~\cite[Corollary~4.3 and Lemma~6.4]
	{Schuster2007Convolutions}.
	Theorem~\ref{thm:hadwiger-classification} therefore
	gives a complete classification of the entire cone
	$\MVal_{n-1}(\R^n)$.
	
	\begin{introcorollary}
		\label{cor:codegree-one-classification}
		Every $\Phi\in\MVal_{n-1}(\R^n)$ is weakly monotone.
		Moreover, a map $\Phi:\K^n\to\K^n$ belongs to
		$\MVal_{n-1}(\R^n)$ if and only if there exists
		a profile $\bar f\in\mathscr W^0$ such that
		\[
		h_{\Phi K}(u)
		=\int_{\Sp^{n-1}}\bar f(\ip{u}{v})\,
		dS_{n-1}(K,v)
		\]
		for every $K\in\K^n$ and $u\in\Sp^{n-1}$.
		The profile $\bar f\in C[-1,1]$ is unique up
		to addition of a linear function $bt$.
	\end{introcorollary}
	
	The situation is markedly different in lower degrees.
	In degree one, Dorrek~\cite{Dorrek2017Endomorphisms}
	constructed even Minkowski endomorphisms that fail
	to be weakly monotone. We extend this result to all
	intermediate degrees by exhibiting a particularly
	simple family of generating functions. More precisely,
	we show that, for every $1\leq j\leq n-2$ and every
	$a>1$ sufficiently close to $1$, the zonal function
	$f$ with profile
	\[
	\bar f(t)=1+at^2
	\]
	generates a smooth and even Minkowski valuation
	$\Phi\in\MVal_j(\R^n)$ that is not weakly monotone
	(see Theorem~\ref{thm:existence-non-w-monotone}).
	In particular, the sufficient conditions for convexity
	in Theorem~\ref{thm:smooth-weak-convexity} are not
	necessary in these degrees, even for quadratic profiles.
	
	We now turn to the classification of monotone Minkowski
	valuations. In this case, the differential inequalities
	simplify considerably. Indeed, monotonicity corresponds
	to taking $c=0$ in the definition of
	$\mathscr W^{n-j-1}$, in which case the nonnegativity
	of $\Box_{n-j+1}\bar f$ already implies that of
	$\A_1\bar f$. Thus, a single differential inequality
	suffices in every degree, and the corresponding generating
	profiles belong to the cone $\mathscr M^{n-j-1}$.
	
	\begin{introtheorem}
		\label{thm:monotone-classification}
		A map $\Phi:\K^n\to\K^n$ belongs to $\MVal(\R^n)$
		and is monotone if and only if it admits the
		representation~\eqref{eq:hadwiger-representation}
		with $a_0,a_n\geq0$ and profiles
		$\bar f_j\in\mathscr M^{n-j-1}$,
		$1\leq j\leq n-1$. All integrals are absolutely
		convergent. The constants $a_0,a_n$ are unique,
		and each profile $\bar f_j$ is unique up to
		addition of a linear function $b_jt$.
	\end{introtheorem}
	
	Theorems~\ref{thm:hadwiger-classification}
	and~\ref{thm:monotone-classification} provide analytic
	descriptions of the corresponding cones of Minkowski
	valuations. In the monotone case, we can go one step
	further and obtain a parametrization entirely in terms
	of convex bodies.
	
	More precisely, we show that the generating profiles
	appearing in Theorem~\ref{thm:monotone-classification}
	can be parametrized by convex bodies of revolution.
	Combining the disk representation of zonal valuations
	established in~\cite{Brauner2024a} with the transformation
	formulas in~\cite{BraunerHofstaetterOrtega2025MixedChristoffel}
	allows us to express every monotone Minkowski valuation
	as a finite sum of mixed volume operators, projection
	body operators, and ball-valued valuations.
	
	To state this representation, for a convex body of
	revolution $L$ about $\R e_n$ and $u\in\Sp^{n-1}$,
	choose $R_u\in\operatorname{SO}(n)$ with $R_ue_n=u$
	and write $L_u=R_uL$. Rotational symmetry ensures
	that $L_u$ is independent of the choice of $R_u$.
	As usual, we write $K^{[j]}$ for $j$ copies of $K$
	in a mixed volume.
	
	\begin{introcorollary}
		\label{cor:monotone-mixed-volume}
		A map $\Phi:\K^n\to\K^n$ belongs to $\MVal(\R^n)$
		and is monotone if and only if there exist
		constants $a_0,a_n\geq0$, $b_1,\ldots,b_{n-2}\geq0$,
		and convex bodies of revolution $L_1,\ldots,L_{n-1}$
		about $\R e_n$ such that
		\begin{equation}\label{eq:monotone-mixed-representation}
			h_{\Phi K}(u)
			=a_0+a_nV_n(K)
			+\sum_{j=1}^{n-1}
			V\bigl(K^{[j]},(L_j)_u^{[n-j]}\bigr)
			+\sum_{j=1}^{n-2}b_jV_j(K|u^\perp)
		\end{equation}
		for every $K\in\K^n$ and $u\in\Sp^{n-1}$.

		Equivalently, there exist constants $a_0,a_n\geq0$
		and convex bodies of revolution $M_1,\ldots,M_{n-1}$
		about $\R e_n$ such that
		\begin{equation}\label{eq:monotone-disk-representation}
			h_{\Phi K}(u)
			=a_0+a_nV_n(K)
			+n\sum_{j=1}^{n-1}
			V\bigl(K^{[j]},D_u^{[n-j-1]},(M_j)_u\bigr)
		\end{equation}
		for every $K\in\K^n$ and $u\in\Sp^{n-1}$, where
		$D_u=B^n\cap u^\perp$ is the unit disk in $u^\perp$.
		Each $M_j$ is unique up to translation along $\R e_n$.
	\end{introcorollary}
	
	The projection terms in \eqref{eq:monotone-mixed-representation}
	cannot in general be omitted. For $j=n-1$, however, the
	corresponding projection body operator is already
	included in the mixed volume representation by choosing
	$L_{n-1}$ to be a suitable line segment parallel
	to $e_n$. In the disk representation~\eqref{eq:monotone-disk-representation},
	the projection formula for mixed volumes shows that, for
	$1\leq j\leq n-1$, adding a segment parallel to $e_n$ to $M_j$
	adds a multiple of $V_j(K|u^\perp)$ to $h_{\Phi K}(u)$.
	
	As a further application of our regularity results,
	we consider the fixed-point problem for Minkowski
	valuations. In~\cite{BraunerOrtega2025MeanSection},
	we established the local uniqueness of Euclidean balls
	as fixed points of even, weakly monotone Minkowski
	valuations of degree greater than one. In
	Appendix~\ref{app:fixed-points}, we show that the
	assumption of weak monotonicity can be omitted.
	
	More precisely, for every nontrivial even
	$\Phi\in\MVal_j(\R^n)$, $1<j\leq n-1$, Euclidean
	balls are the only fixed points of $\Phi$, up to
	translations and positive dilations, in some $C^2$
	neighborhood of the unit ball. In particular, this
	result applies to the non-weakly monotone Minkowski
	valuations of degree greater than one constructed
	in Theorem~\ref{thm:existence-non-w-monotone}.
	
	\subsection*{Organization of the paper}
	
	In Section~\ref{sec:convexity}, we prove
	Theorem~\ref{thm:smooth-weak-convexity} by first
	considering polytopes and exploiting the geometry
	of their normal cones. We also outline an alternative
	approach based on smooth convex bodies.
	
	Section~\ref{sec:regularity-generating-function}
	is devoted to the regularity of generating functions.
	Using a dimension reduction argument based on the
	pushforward of Minkowski valuations, we establish
	the estimates needed to prove
	Lemma~\ref{lem:generating-profile-integrability}.
	
	In Section~\ref{sec:monotonicity}, we characterize
	monotonicity and weak monotonicity of homogeneous zonal
	valuations in terms of differential inequalities and
	show that both properties pass to the homogeneous
	components of a zonal valuation.
	
	Section~\ref{sec:classification} contains the proofs
	of our classification theorems and their geometric
	consequences. We conclude the section by constructing
	explicit examples of even Minkowski valuations that
	fail to be weakly monotone.
	
	Appendices~\ref{app:pole-regularity}--\ref{app:mollification}
	collect several auxiliary results and technical proofs.
	In Appendix~\ref{app:fixed-points}, we derive polar
	cap estimates and apply them to the fixed-point problem
	for even Minkowski valuations. Finally, in
	Appendix~\ref{app:vector-field}, we return to the proof
	of Theorem~\ref{thm:smooth-weak-convexity} and explain
	how the case $j=1$ leads to the construction of the
	tangential vector field used in
	Section~\ref{subsec:tangential-vector-field}.
	
	\section{The convexity theorem}
	\label{sec:convexity}
	
	We first prove Theorem~\ref{thm:smooth-weak-convexity} for polytopes. We begin by outlining the main ideas of the proof. For the rotated kernel $f^v(u)=\bar f(\ip{u}{v})$, let $D^2f^v$ denote the Hessian of its $1$-homogeneous extension. For a unit vector $\xi\in u^\perp$ and $t=\ip{u}{v}\in(-1,1)$, we have
	$$
	\ip{\xi}{D^2f^v(u)\xi}
	=(\A_1\bar f)(t)+\bar f''(t)\ip{\xi}{v}^{2}.
	$$	
	For $j<n-1$, we construct a tangential vector field $Y_{E_A}^c$ on the great sphere containing each normal cell $C_A$ (the spherical normal cells $C_A$ and the subspaces $E_A$ are defined in the next subsection, and the formula for $Y_{E_A}^c$ is given in Section~\ref{subsec:tangential-vector-field}). Subtracting the divergence of the field from the directional Hessian leaves a linear term and a remainder. The differential inequalities in the hypotheses of Theorem~\ref{thm:smooth-weak-convexity} ensure that this remainder is nonnegative. Thus, for $v\in C_A$,
	$$
	\ip{\xi}{D^2f^v(u)\xi}
	\geq \operatorname{div}_{E_A}Y_{E_A}^c(v)
	+\frac{2(n-j)c}{n-j+1}\,\ip{u}{v}.
	$$
	The boundary terms from the divergence theorem cancel by the conormal balance identity, so the weighted total divergence vanishes. The linear term integrates to zero because area measures are centered, that is, $\int_{\Sp^{n-1}} v\,dS_j(P,v)=0$. This gives the required Hessian bound for the convolution. For $j=n-1$, the same bound follows directly from the differential inequalities and the centering identity. The general case follows by approximation.
	
	\subsection{Area measures of a polytope}
	\label{subsec:polytope-area-measures}
	
	\begin{figure}[!t]
		\centering
		\includegraphics[width=0.6\textwidth]{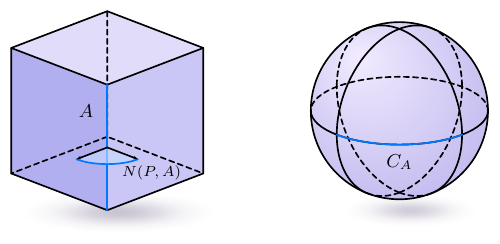}
		\caption{The normal cone $N(P,A)$ of an edge $A$ in dimension three (left) and its spherical normal cell $C_A$, a great-circle arc (right).}
		\label{fig:normal-cones}
	\end{figure}
	
	As mentioned in the introduction, the area measures of a polytope can be described explicitly in terms of its faces and their outer normal directions. Let $P\in\K^n$ be a full-dimensional polytope and fix $1\leq j\leq n-1$. For each $j$-dimensional face $A$ of $P$, its normal cone is defined by
	\[
	N(P,A)
	=
	\bigl\{v\in\R^n \colon \ip{v}{y-x}\leq 0
	\text{ for all }y\in P\text{ and }x\in A\bigr\}.
	\]
	Thus, a nonzero vector $v$ belongs to $N(P,A)$ precisely when the supporting hyperplane of $P$ with outer normal $v$ contains $A$. Every vector in $N(P,A)$ is orthogonal to the directions parallel to $A$, and the cone spans the $(n-j)$-dimensional subspace $E_A=\operatorname{lin}(A-A)^\perp$. Its intersection with the unit sphere, $C_A=N(P,A)\cap\Sp^{n-1}$, is a spherical polytope of dimension $n-j-1$ in the great sphere $\Sp^{n-1}\cap E_A$ (see Figure~\ref{fig:normal-cones}). We call $C_A$ the spherical normal cell of $A$.
	
	The area measure of order $j$ is obtained by weighting each spherical normal cell by the $j$-dimensional volume of the corresponding face, with a common normalization factor. More precisely,
	\begin{equation}\label{eq:polytope}
		S_j(P,\,\cdot\,)
		=
		\tbinom{n-1}{j}^{-1}
		\sum_{\dim A=j}
		V_j(A)\,
		\mathcal{H}^{n-j-1}\!|_{C_A},
	\end{equation}
	where the sum runs over all $j$-dimensional faces of $P$, $V_j$ is the $j$th intrinsic volume, and $\mathcal{H}^{n-j-1}\!|_{C_A}$ is the restriction of $(n-j-1)$-dimensional Hausdorff measure to $C_A$. For $j=n-1$, each $C_A$ consists of a single point, the outer unit normal to the facet $A$. This gives the usual discrete surface area measure, with mass $V_{n-1}(A)$ at that normal.

	\subsection{Normal and conormal vectors}
	\label{subsec:normal-conormal-vectors}
	
	Fix $0\leq j\leq n-2$ and let $G$ be a $(j+1)$-dimensional face of $P$. For every facet $A$ of $G$, the spherical normal cell $C_G$ is a codimension-one face of $C_A$.
	
\begin{figure}[!t]
		\centering
		\includegraphics[width=0.75\textwidth]{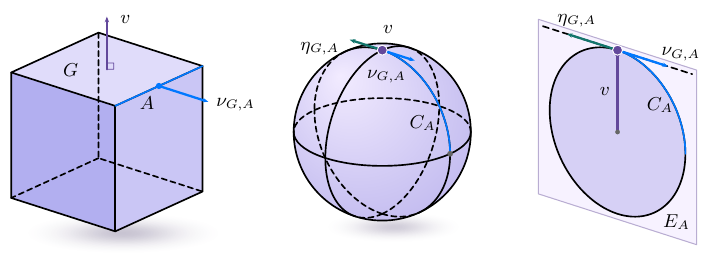}
		\caption{The outer unit normal $\nu_{G,A}$ to $A$ within $G$ (left). At $v\in C_G$, the vector $\nu_{G,A}$ points into $C_A$ and the outward conormal $\eta_{G,A}$ points out (centre). The same directions in $E_A$ (right).}
		\label{fig:spherical-conormal}
	\end{figure}

	Let $L_G=\operatorname{lin}(G-G)$ be the linear subspace parallel to the affine hull of $G$, and set $E_G=L_G^\perp$. For each facet $A$ of $G$, let $\nu_{G,A}$ be the outer unit normal to $A$ in the affine hull of $G$. Since $A$ has codimension one in $G$, we have the orthogonal decomposition
	\[
	E_A=E_G\oplus\R\nu_{G,A}.
	\]
	For every $v\in C_G$, the \emph{outward spherical conormal} $\eta_{G,A}$ is the unit vector tangent to $\Sp^{n-1}\cap E_A$ at $v$, orthogonal to the tangent space of $\Sp^{n-1}\cap E_G$ at $v$, and pointing out of $C_A$ across $C_G$. The outward spherical conormal is constant along $C_G$ and is given by
	\[
	\eta_{G,A}=-\nu_{G,A}.
	\]
	Figure~\ref{fig:spherical-conormal} illustrates these directions for an edge $A$ of a facet $G$ in dimension three.
	
	The divergence theorem and the relation $\eta_{G,A}=-\nu_{G,A}$ give the following balance identities.
	
	\begin{proposition}
		\label{prop:normal-conormal-balance}
		Let $G$ be a $(j+1)$-dimensional face of $P$. Then
		$$
		\sum_{A\text{ facet of }G} V_j(A)\,\nu_{G,A}=0
		\qquad\text{and}\qquad
		\sum_{A\text{ facet of }G} V_j(A)\,\eta_{G,A}=0.
		$$
	\end{proposition}
	\begin{proof}
		Let $X$ be a constant vector field with values in $L_G$. The divergence theorem in the affine hull of $G$ gives
		$$
		0 =\int_G \operatorname{div}X\,d\mathcal H^{j+1} =\int_{\partial G}\ip{X}{\nu_G}\,d\mathcal H^j =\sum_{A\text{ facet of }G} V_j(A)\,\ip{X}{\nu_{G,A}},
		$$
		where $\nu_G$ is the outer unit normal to the relative boundary $\partial G$. Since $X$ is arbitrary, the first identity follows. The second follows from $\eta_{G,A}=-\nu_{G,A}$.
	\end{proof}
	
	\subsection{The tangential vector field}
	\label{subsec:tangential-vector-field}
	
	To estimate the directional Hessian, we introduce a tangential vector field on each normal cell. The conormal balance identity will make the boundary terms cancel when we sum over the cells. Fix $1\leq j\leq n-2$, $u\in\Sp^{n-1}$, and a unit vector $\xi\in u^\perp$. For each $j$-dimensional face $A$ of $P$, we define the field $Y_{E_A}^c$ on the great sphere $\Sp^{n-1}\cap E_A$ by
	\begin{equation}\label{eq:weak-corrected-vector-field}
		Y_{E_A}^c(v)
		=\left[(\A_1\bar f)(t)-\frac{(n-j)c}{n-j+1}\,t\right]Z_{E_A}(v)
		+\frac{(n-j)c}{n-j+1}\,X_{E_A}(v).
	\end{equation}
	Here $c$ is the constant in the hypotheses of Theorem~\ref{thm:smooth-weak-convexity}. Writing $E=E_A$, we set $t=\ip{u}{v}$ and $s=\ip{\xi}{v}$ and define
	\begin{align*}
		X_E(v) &= s\bigl(s\nabla_E t-t\nabla_E s\bigr),\\
		Z_E(v) &= \bigl(s+t\ip{u_E}{\xi_E}\bigr)\nabla_E s + t\norm{\xi_{E^\perp}}^2\nabla_E t.
	\end{align*}
	For a vector $x$, we write $x_E$ and $x_{E^\perp}$ for its orthogonal projections onto $E$ and $E^\perp$, respectively. The gradient $\nabla_E$ acts on $v$ in the great sphere $\Sp^{n-1}\cap E$.
	
	In Appendix~\ref{app:vector-field}, we explain how to
	arrive at~\eqref{eq:weak-corrected-vector-field}. In
	particular, we show that in degree one the field $Z_E$
	is uniquely determined within a natural quadratic ansatz.
	
	\begin{lemma}
		\label{lem:pole-extension}
		The field $Y_{E_A}^c$ extends to a $C^1$ tangential vector field on $\Sp^{n-1}\cap E_A$.
	\end{lemma}
	The proof is given in Appendix~\ref{app:pole-regularity}.
	
	To handle the correction proportional to $c$ in $Y_{E_A}^c$, we first derive a stronger form of the inequality for $\A_1\bar{f}(t)$.
	
	\begin{lemma}
		\label{lem:strongerA1}
		Let $2\leq j\leq n-2$ and let $f\in C^2(\Sp^{n-1})$
		be zonal with profile $\bar f$. Suppose that the two
		differential inequalities in
		Theorem~\ref{thm:smooth-weak-convexity} hold with the
		same constant $c\in\R$. Then, for every $t\in(-1,1)$,
		\[
		(\A_1\bar f)(t)-ct
		\geq \frac{n-j-1}{n-j+1}\frac{ct(1-t^2)}{1+(n-j-1)t^2}.
		\]
	\end{lemma}
	
	\begin{proof}
		For $ct\leq0$, the right-hand side is nonpositive and the left-hand side is nonnegative by assumption. For $ct>0$, reflecting the profile and changing the sign of $c$ if needed reduces to $c>0$ and $0<t<1$. Multiply the difference between the two sides by $(1-t^2)^{(n-j)/2}$. Using $(\A_1\bar f)'(t)=-t\bar f''(t)$, the derivative of this product is
		$$
		-(n-j)t(1-t^2)^{(n-j-2)/2}
		\left[(\Box_{n-j+1}\bar f)(t)-ct\right] -\frac{2(n-j)c}{n-j+1}
		\frac{(1-t^2)^{(n-j)/2}}{[1+(n-j-1)t^2]^2}\leq0.
		$$
		The product tends to zero as $t\to1$, since $(\A_1\bar f)(t)$ has a finite endpoint limit by Appendix~\ref{app:pole-regularity}. It is therefore nonnegative on $(0,1)$, which gives the desired inequality.
	\end{proof}
	
	For $j\geq2$, the preceding lemma and the second-order
	inequality make both bracketed terms in the following
	identity nonnegative. For $j=1$, the coefficient of
	the first bracket vanishes identically.
	
	\begin{lemma}
		\label{lem:weak-local-divergence-identity}
		For $E=E_A$, there are smooth nonnegative functions $A_E,B_E$ on $\Sp^{n-1}\cap E$, with $A_E\equiv0$ when $j=1$, such that
		\begin{align}\label{eq:weak-local-divergence-identity}
			\ip{\xi}{D^2 f^v(u)\xi}
			&=\operatorname{div}_E Y_E^c(v)+\frac{2(n-j)c}{n-j+1}\,t\notag\\
			&\qquad +A_E(v)\left[(\A_1\bar f)(t)-ct
			-\frac{n-j-1}{n-j+1}\frac{ct(1-t^2)}{1+(n-j-1)t^2}\right]\notag\\
			&\qquad +(n-j)B_E(v)\left[(\Box_{n-j+1}\bar f)(t)-ct\right].
		\end{align}
		Under the differential inequalities in Theorem~\ref{thm:smooth-weak-convexity}, it follows that
		\begin{equation}\label{eq:weak-local-curvature-bound}
			\ip{\xi}{D^2 f^v(u)\xi}
			\geq\operatorname{div}_E Y_E^c(v)+\frac{2(n-j)c}{n-j+1}\,t
			\qquad \text{for all }v\in\Sp^{n-1}\cap E.
		\end{equation}
		For $j=1$, the second-order inequality alone suffices.
	\end{lemma}
	
	\begin{proof}
		For $|t|<1$, set
		\begin{align*}
			A_E(v)
			&=\frac{1+(n-j-1)t^2}{1-t^2}
			\left(\norm{u_{E^\perp}}^2\norm{\xi_{E^\perp}}^2
			-\ip{u_E}{\xi_E}^2\right),\\
			B_E(v)
			&=\left(s+\frac{t}{2}\ip{u_E}{\xi_E}\right)^2
			+\frac{t^2(3+t^2)}{4(1-t^2)}\ip{u_E}{\xi_E}^2
			+\frac{t^2\norm{\xi_{E^\perp}}^2}{1-t^2}\norm{\nabla_E t}^2.
		\end{align*}
		Since $u\perp\xi$, the inner products of their projections onto $E$ and $E^\perp$ are opposite. Cauchy--Schwarz gives
		$$
		\ip{u_E}{\xi_E}^2
		=\ip{u_{E^\perp}}{\xi_{E^\perp}}^2
		\leq \norm{u_{E^\perp}}^2\norm{\xi_{E^\perp}}^2.
		$$
		Thus $A_E\geq0$, and the formula for $B_E$ gives $B_E\geq0$. If $u\in E$, the two coefficients reduce to $A_E=0$ and $B_E=s^2+t^2\norm{\xi_{E^\perp}}^2$, so they extend smoothly through the poles.
		
		Using $\nabla_E t=u_E-tv$, $\Delta_E t=-(n-j-1)t$, and the corresponding formulas for $s$, we obtain
		\begin{align*}
			\operatorname{div}_E Z_E &=1-A_E-(n-j)B_E,\\
			t\ip{\nabla_E t}{Z_E} &=(1-t^2)B_E-s^2,\\
			\operatorname{div}_E X_E-\ip{\nabla_E t}{Z_E}
			&=t\left[B_E+\frac{A_E}{1+(n-j-1)t^2}-1\right].
		\end{align*}
		Since $(\A_1\bar f)'(t)=-t\bar f''(t)$, the product rule applied to \eqref{eq:weak-corrected-vector-field} gives
		\begin{align*}
			\operatorname{div}_E Y_E^c
			&=(\A_1\bar f)(t)\operatorname{div}_E Z_E
			-t\bar f''(t)\ip{\nabla_E t}{Z_E}\\
			&\qquad+\frac{(n-j)c}{n-j+1}
			\left[\operatorname{div}_E X_E-\ip{\nabla_E t}{Z_E}
			-t\operatorname{div}_E Z_E\right].
		\end{align*}
		Substituting the three identities above and using the Hessian formula
		$$
		\ip{\xi}{D^2 f^v(u)\xi}=(\A_1\bar f)(t)+s^2\bar f''(t)
		$$
		gives \eqref{eq:weak-local-divergence-identity}. The identity extends to the poles by Lemma~\ref{lem:pole-extension} and the endpoint limits in its proof.
		
		The second bracket in \eqref{eq:weak-local-divergence-identity} is nonnegative by the second-order inequality. For $j\geq2$, the first bracket is nonnegative by Lemma~\ref{lem:strongerA1}. For $j=1$, the space $E^\perp$ is one-dimensional, so $u_{E^\perp}$ and $\xi_{E^\perp}$ are linearly dependent. Equality holds in the Cauchy--Schwarz inequality above, and hence $A_E=0$. This proves \eqref{eq:weak-local-curvature-bound}.
	\end{proof}
	
	Each boundary cell $C_G$ contributes once for every facet $A$ of $G$ when we integrate the divergence term in \eqref{eq:weak-local-curvature-bound}. The conormal balance identity makes these contributions cancel.
	
	\begin{lemma}
		\label{lem:weak-boundary-cancellation}
		For every $(j+1)$-dimensional face $G$ of $P$ and every $v\in C_G$,
		\begin{equation}\label{eq:weak-boundary-cancellation}
			\sum_{A\text{ facet of }G} V_j(A)
			\,\ip{Y_{E_A}^c(v)}{\eta_{G,A}}=0.
		\end{equation}
		Consequently, summing over the $j$-dimensional faces of $P$ gives
		\begin{equation}\label{eq:weak-total-divergence}
			\sum_{\dim A=j} V_j(A)
			\int_{C_A} \operatorname{div}_{E_A}Y_{E_A}^c(v)\,
			d\mathcal H^{n-j-1}(v)=0.
		\end{equation}
	\end{lemma}
	
	\begin{proof}
		Fix $v\in C_G$ and a facet $A$ of $G$. Since $E_A=E_G\oplus\R\eta_{G,A}$, we have
		\begin{align*}
			\ip{u_{E_A}}{\xi_{E_A}}
			&=\ip{u_{E_G}}{\xi_{E_G}}
			+\ip{u}{\eta_{G,A}}\ip{\xi}{\eta_{G,A}},\\
			\Vert\xi_{E_A^\perp}\Vert^2
			&=\Vert\xi_{E_G^\perp}\Vert^2-\ip{\xi}{\eta_{G,A}}^2.
		\end{align*}
		Since $v\perp\eta_{G,A}$, the conormal components of $\nabla_{E_A}t$ and $\nabla_{E_A}s$ are $\ip{u}{\eta_{G,A}}$ and $\ip{\xi}{\eta_{G,A}}$, respectively. Substituting gives
		\begin{align*}
			\ip{X_{E_A}(v)}{\eta_{G,A}}
			&=\ip{s^2u-ts\xi}{\eta_{G,A}},\\
			\ip{Z_{E_A}(v)}{\eta_{G,A}}
			&=\ip{\bigl(s+t\ip{u_{E_G}}{\xi_{E_G}}\bigr)\xi
				+t\Vert\xi_{E_G^\perp}\Vert^2u}{\eta_{G,A}}.
		\end{align*}
		Both expressions pair $\eta_{G,A}$ with a vector independent of $A$. The same holds for $Y_{E_A}^c$ by \eqref{eq:weak-corrected-vector-field}, whose scalar coefficients depend on $t$ alone and take their continuous values at the poles. The conormal balance in Proposition~\ref{prop:normal-conormal-balance} gives \eqref{eq:weak-boundary-cancellation}.
		
		The fields are $C^1$ by Lemma~\ref{lem:pole-extension}, so the spherical divergence theorem on each $C_A$ gives
		\[
		\int_{C_A}\operatorname{div}_{E_A}Y_{E_A}^c(v)\,d\mathcal H^{n-j-1}(v)
		=\int_{\partial C_A}\ip{Y_{E_A}^c(v)}{\eta_A(v)}\,d\mathcal H^{n-j-2}(v).
		\]
		Here $\partial C_A$ is taken in the great sphere $\Sp^{n-1}\cap E_A$, and $\eta_A$ is its outward unit conormal.
		
		The codimension-one boundary faces of $C_A$ are the cells $C_G$ for which $A$ is a facet of $G$. On each such face, the conormal in the boundary integral is $\eta_{G,A}$. Multiplying by $V_j(A)$, summing over $A$, and regrouping by $G$ gives
		\begin{align*}
			&\sum_{\dim A=j} V_j(A)\int_{\partial C_A}
			\ip{Y_{E_A}^c(v)}{\eta_A(v)}\,d\mathcal H^{n-j-2}(v)\\
			&\qquad=\sum_{\dim A=j} V_j(A)
			\sum_{\substack{\dim G=j+1\\A\text{ facet of }G}}
			\int_{C_G}\ip{Y_{E_A}^c(v)}{\eta_{G,A}}\,d\mathcal H^{n-j-2}(v)\\
			&\qquad=\sum_{\dim G=j+1}\int_{C_G}
			\left[\sum_{A\text{ facet of }G}V_j(A)\,
			\ip{Y_{E_A}^c(v)}{\eta_{G,A}}\right]d\mathcal H^{n-j-2}(v)=0,
		\end{align*}
		where the last equality follows from \eqref{eq:weak-boundary-cancellation}.
	\end{proof}
	
	\subsection{Proof of Theorem~\ref{thm:smooth-weak-convexity}}
	\label{subsec:proof-convexity}
	
	Let $P$ be a full-dimensional polytope and put $H=S_j(P,\cdot)*f$. As for $f^v$, we write $D^2H$ for the Hessian of the $1$-homogeneous extension. Fix orthogonal unit vectors $u,\xi$ and set $t=\ip{u}{v}$ and $s=\ip{\xi}{v}$. The kernels $f^v$ are rotations of $f$, so their $C^2$ norms are uniformly bounded and we can differentiate under the integral to obtain
	\[
	\ip{\xi}{D^2H(u)\xi}
	=\int_{\Sp^{n-1}}\ip{\xi}{D^2 f^v(u)\xi}\,dS_j(P,v).
	\]
	
	For $j<n-1$, integrating \eqref{eq:weak-local-curvature-bound} and using \eqref{eq:polytope} gives
	\begin{align*}
		\ip{\xi}{D^2H(u)\xi}
		&\geq \tbinom{n-1}{j}^{-1}
		\sum_{\dim A=j} V_j(A)
		\int_{C_A}\operatorname{div}_{E_A}Y_{E_A}^c(v)\,
		d\mathcal H^{n-j-1}(v)\\
		&\qquad +\frac{2(n-j)c}{n-j+1}\int_{\Sp^{n-1}}t\,dS_j(P,v)
		=0.
	\end{align*}
	The first term vanishes by \eqref{eq:weak-total-divergence}, and the second vanishes because $S_j(P,\cdot)$ is centered.
	
	For $j=n-1$ and $|t|<1$, the directional Hessian can be written as
	\[
	\ip{\xi}{D^2 f^v(u)\xi}
	=\left(1-\frac{s^2}{1-t^2}\right)(\A_1\bar f)(t)
	+\frac{s^2}{1-t^2}(\Box_2\bar f)(t)
	\geq ct.
	\]
	Indeed, $s^2\leq1-t^2$ because $u$ and $\xi$ are orthogonal unit vectors, and both operator values are at least $ct$ by hypothesis. The bound extends to $v=\pm u$ by continuity. Integrating and using centering again gives
	\[
	\ip{\xi}{D^2H(u)\xi}\geq c\int_{\Sp^{n-1}}t\,dS_{n-1}(P,v)=0.
	\]
	
	Thus $D^2H(u)$ is positive semidefinite on $u^\perp$ for every $u$. By homogeneity the radial direction lies in the kernel of the Hessian, so the extension is convex along every segment avoiding the origin. The convexity inequality extends to all segments by continuity. Hence $H$ is a support function.
	
	Finally, for any $K\in\mathcal K^n$, take full-dimensional polytopes $P_m$ converging to $K$ in the Hausdorff metric. By weak continuity of the area measures and continuity of the kernel, $S_j(P_m,\cdot)*f$ converges pointwise on $\Sp^{n-1}$ to $S_j(K,\cdot)*f$. The $1$-homogeneous extensions also converge pointwise on $\R^n$, and their limit is convex and positively homogeneous. It is therefore the support function of a convex body.\qed

		\subsection{An approach via smooth convex bodies}
		\label{subsec:smooth-convex-bodies}
		
		We conclude this section by outlining an alternative
		approach to Theorem~\ref{thm:smooth-weak-convexity}
		based on smooth convex bodies. The main idea is to
		construct a global tangential vector field on the sphere
		whose divergence admits a decomposition analogous to
		the one obtained for polytopes. In this setting, the
		cancellation of boundary terms resulting from the
		conormal balance identity is replaced by the
		divergence-free property of cofactor tensors associated
		with spherical Hessians.
		
		Let $K\in\K^n$ be a convex body with $h_K\in
		C^3(\Sp^{n-1})$ and fix $1\leq j\leq n-2$. Recall
		that, for $g\in C^2(\Sp^{n-1})$, the restriction of
		the Hessian of its $1$-homogeneous extension to the
		tangent space at $v$ is given by
		\[
		D^2g(v)|_{v^\perp}
		=\nabla_{\Sp}^2g(v)+g(v)\operatorname{Id}.
		\]
		Throughout this subsection, we identify $D^2g(v)$
		with this restriction.
		
		Writing $H=D^2h_K$, the area measure of order $j$
		of $K$ is given by
		\[
		dS_j(K,v)=\binom{n-1}{j}^{-1}\rho_K(v)\,dv,
		\qquad
		\rho_K(v)=\sigma_j(H(v)),
		\]
		where $\sigma_j$ denotes the $j$th elementary symmetric
		function of the eigenvalues.
		
		Fix orthogonal unit vectors $u,\xi\in\Sp^{n-1}$ and,
		as before, write $t=\ip{u}{v}$ and $s=\ip{\xi}{v}$.
		Consider the function
		\[
		q(v)=\frac12 s^2,
		\qquad
		D^2q=\nabla_{\Sp}s\otimes\nabla_{\Sp}s
		-\frac{s^2}{2}\operatorname{Id}.
		\]
		We introduce two symmetric tensor fields $A$ and $B$
		on $\Sp^{n-1}$ as the coefficients of $x^j$ and
		$x^jy$, respectively, in the matrix-valued polynomial
		\begin{equation}\label{eq:smooth-cofactor-polynomial}
			\operatorname{cof}
			\bigl(\operatorname{Id}+xH+yD^2q\bigr).
		\end{equation}
		Since $\operatorname{Id}+xH+yD^2q$ is a spherical
		Hessian, the Codazzi identity implies that its cofactor
		tensor is divergence-free. Comparing coefficients,
		we obtain
		\begin{equation}\label{eq:smooth-divergence-free}
			\operatorname{div}_{\Sp}A
			=\operatorname{div}_{\Sp}B=0.
		\end{equation}
		
		To describe the geometric meaning of these tensors,
		fix $v\in\Sp^{n-1}$ and write
		\[
		H(v)=\sum_{i=1}^{n-1}b_i\otimes b_i,
		\qquad b_i\in v^\perp,
		\]
		which is possible since $H(v)$ is positive semidefinite.
		For every $J\subseteq\{1,\ldots,n-1\}$ with $|J|=j$,
		set
		\[
		w_J=\det\bigl(\ip{b_i}{b_k}\bigr)_{i,k\in J},
		\qquad
		E_J=\operatorname{span}\{b_i:i\in J\}^{\perp}.
		\]
		In the following, we omit terms for which $w_J=0$.
		In particular, each $E_J$ is an $(n-j)$-dimensional
		subspace containing $v$, and the Cauchy--Binet formula
		gives
		\begin{equation}\label{eq:smooth-area-decomposition}
			\rho_K(v)=\sum_{|J|=j}w_J.
		\end{equation}
		
		For an $(n-j)$-dimensional subspace $E$ containing $v$,
		let $D_E^2q$ denote the spherical Hessian of the
		restriction of $q$ to $\Sp^{n-1}\cap E$ and put
		\[
		N_E=(\tr D_E^2q)\operatorname{Id}-D_E^2q.
		\]
		As above, the Codazzi identity implies that $N_E$
		is divergence-free on $\Sp^{n-1}\cap E$.
		
		The following observation provides the connection
		with the tangential vector fields introduced in
		Section~\ref{subsec:tangential-vector-field}.
		
		\begin{lemma}\label{lem:smooth-divergence-decomposition}
			With the above notation, we have
			\[
			A(v)=\sum_{|J|=j}w_JP_{E_J},
			\qquad
			B(v)=\sum_{|J|=j}w_JN_{E_J}P_{E_J},
			\]
			where the projections are restricted to $v^\perp$.
			Consequently, for any two $C^1$ tangential vector
			fields $V$ and $W$ on $\Sp^{n-1}$,
			\begin{align}
				&\operatorname{div}_{\Sp}(AV+BW)(v)\notag\\
				&\qquad=\sum_{|J|=j}w_J
				\operatorname{div}_{E_J}
				\bigl(P_{E_J}V+N_{E_J}P_{E_J}W\bigr)(v).
				\label{eq:smooth-divergence-decomposition}
			\end{align}
		\end{lemma}
		
		\begin{proof}
			For any symmetric endomorphism $M$ of $v^\perp$,
			the coefficient of $x^j$ in $\det(M+xH)$ is
			\[
			\sum_{|J|=j}w_J
			\det\bigl(M|_{E_J\cap v^\perp}\bigr),
			\]
			where the restriction denotes the compression of
			$M$ to the corresponding subspace. This follows
			from multilinearity of the determinant by expanding
			$H$ as a sum of rank-one operators.
			
			Differentiating this identity with respect to $M$
			and evaluating at $M=\operatorname{Id}+yD^2q$,
			the constant and linear coefficients in $y$ give
			the asserted expressions for $A$ and $B$,
			respectively.
			
			By~\eqref{eq:smooth-divergence-free},
			\[
			\operatorname{div}_{\Sp}(AV+BW)
			=\tr(A\nabla_{\Sp}V)+\tr(B\nabla_{\Sp}W).
			\]
			Substituting the preceding expressions for $A$
			and $B$, and using that great spheres are totally
			geodesic and that $N_E$ is divergence-free,
			yields~\eqref{eq:smooth-divergence-decomposition}.
		\end{proof}
		
		We are now in a position to construct the global
		tangential vector field. To this end, observe that
		\[
		D_E^2q=\nabla_Es\otimes\nabla_Es
		-\frac{s^2}{2}\operatorname{Id}.
		\]
		Consequently, the vector fields $X_E$ and $Z_E$
		introduced in
		Section~\ref{subsec:tangential-vector-field}
		admit the following expressions
		\begin{align*}
			X_E&=s(s\nabla_Et-t\nabla_Es),\\
			Z_E&=s(1+t^2)\nabla_Es
			+t\left(1-\frac{n-j}{2}s^2\right)\nabla_Et
			-tN_E\nabla_Et.
		\end{align*}
		This suggests defining their global counterparts by
		\begin{align*}
			\mathcal X_K
			&=sA(s\nabla_{\Sp}t-t\nabla_{\Sp}s),\\
			\mathcal Z_K
			&=A\left(
			s(1+t^2)\nabla_{\Sp}s
			+t\left(1-\frac{n-j}{2}s^2\right)
			\nabla_{\Sp}t
			\right)
			-tB\nabla_{\Sp}t.
		\end{align*}
		In analogy with~\eqref{eq:weak-corrected-vector-field},
		we then set
		\begin{equation}\label{eq:smooth-corrected-vector-field}
			\mathcal Y_K^c
			=\left[(\A_1\bar f)(t)
			-\frac{(n-j)c}{n-j+1}t\right]\mathcal Z_K
			+\frac{(n-j)c}{n-j+1}\mathcal X_K.
		\end{equation}
		
		By Lemma~\ref{lem:smooth-divergence-decomposition},
		the resulting vector field satisfies
		\[
		\operatorname{div}_{\Sp}\mathcal Y_K^c(v)
		=\sum_{|J|=j}w_J
		\operatorname{div}_{E_J}Y_{E_J}^c(v)
		\]
		whenever $v\neq\pm u$. In particular, the local
		divergence inequality~\eqref{eq:weak-local-curvature-bound},
		together with~\eqref{eq:smooth-area-decomposition}
		and the nonnegativity of the weights $w_J$, gives
		\begin{equation}\label{eq:smooth-curvature-bound}
			\rho_K(v)\ip{\xi}{D^2f^v(u)\xi}
			\geq
			\operatorname{div}_{\Sp}\mathcal Y_K^c(v)
			+\frac{2(n-j)c}{n-j+1}t\rho_K(v).
		\end{equation}
		
		The remainder of the argument proceeds as in the
		polyhedral case. Indeed, integrating
		\eqref{eq:smooth-curvature-bound} over the sphere,
		we obtain
		\begin{align*}
			\binom{n-1}{j}
			\ip{\xi}{D^2(S_j(K,\cdot)\ast f)(u)\xi}
			&\geq
			\int_{\Sp^{n-1}}
			\operatorname{div}_{\Sp}\mathcal Y_K^c(v)\,dv\\
			&\qquad\quad+
			\frac{2(n-j)c}{n-j+1}
			\int_{\Sp^{n-1}}t\rho_K(v)\,dv
			=0.
		\end{align*}
		The first integral vanishes by the divergence theorem,
		while the second vanishes by the centering of
		$S_j(K,\cdot)$. To justify the former, one can first
		integrate over the complement of small spherical caps
		about $\pm u$ and then let their radii tend to zero.
		The boundary contributions vanish since
		$\mathcal Y_K^c$ is bounded near the poles by the
		endpoint estimates in Appendix~\ref{app:pole-regularity}.
		
		Thus, $S_j(K,\cdot)\ast f$ is a support function.
		The case $j=n-1$ follows directly from the argument
		in the preceding subsection, and the passage to
		arbitrary convex bodies follows by approximation.	
	
	\section{Regularity of the generating function}
	\label{sec:regularity-generating-function}
	
	In this section, we establish the regularity and integrability properties of generating functions needed for the classification theorems stated in the introduction. In particular, we prove Lemma~\ref{lem:generating-profile-integrability}, which ensures that the integral representations in Theorems~\ref{thm:hadwiger-classification} and~\ref{thm:monotone-classification} are absolutely convergent and require no principal-value interpretation. We also obtain quantitative estimates for generating functions and their derivatives near the poles.
	
	Our main tool is the pushforward operation, which allows us to study the generating function of a homogeneous Minkowski valuation through that of a Minkowski endomorphism in a lower-dimensional space. We begin by recalling this operation and describing its action on generating functions. We then use the resulting reduction in dimension to sharpen the known regularity estimates and establish the integrability and polar-cap bounds.
	
	\subsection{Pushforward}
	\label{subsec:pushforward}
	
	We denote by $\operatorname{Val}(\R^n)$ the space of continuous, translation invariant, real-valued valuations on $\K^n$. Thus, $\varphi\in\operatorname{Val}(\R^n)$ satisfies
	\begin{equation}
		\varphi(K\cup L)+\varphi(K\cap L)=\varphi(K)+\varphi(L)
	\end{equation}
	whenever $K,L,K\cup L\in\K^n$. For $0\leq j\leq n$, we write $\operatorname{Val}_j(\R^n)$ for the subspace of valuations homogeneous of degree $j$, that is, $\varphi(\lambda K)=\lambda^j\varphi(K)$ for every $\lambda>0$ and $K\in\K^n$.
	
	We recall that every $\varphi\in\operatorname{Val}_j(\R^n)$, with $1\leq j\leq n-1$, admits a unique continuous, symmetric polarization $\overline{\varphi}:(\K^n)^j\to\R$ which is translation invariant and Minkowski additive in each argument. In particular, for any $K_1,\ldots,K_N\in\K^n$ and $\lambda_1,\ldots,\lambda_N\geq0$,
	\begin{equation}
		\varphi(\lambda_1K_1+\cdots+\lambda_NK_N)
		=\sum_{i_1,\ldots,i_j=1}^N
		\lambda_{i_1}\cdots\lambda_{i_j}
		\overline{\varphi}(K_{i_1},\ldots,K_{i_j}).
	\end{equation}
	This polynomial structure allows us to define the pushforward of a valuation under an orthogonal projection.
	
	\begin{definition}
		Let $1\leq m\leq n-1$ and $E\in\operatorname{Gr}_m(\R^n)$. The pushforward of a continuous, translation invariant valuation $\varphi\in\operatorname{Val}(\R^n)$ with respect to the orthogonal projection $P_E:\R^n\to E$ is defined by
		\begin{equation}\label{eq:pushforward_scalar}
			({P_E}_*\varphi)(K)
			:=\frac{1}{\kappa_{n-m}(n-m)!}
			\left.\frac{d^{n-m}}{dt^{n-m}}\right|_{t=0^+}
			\varphi(K+tB(E^\perp)),
			\qquad K\in\K^m(E).
		\end{equation}
	\end{definition}
	
	If $\varphi\in\operatorname{Val}_j(\R^n)$ and $j\geq n-m$, its pushforward is homogeneous of degree $j+m-n$. More precisely, the polarization formula gives
	\begin{equation}\label{eq:pushforward_polarization}
		({P_E}_*\varphi)(K)
		=\frac{\binom{j}{n-m}}{\kappa_{n-m}}
		\overline{\varphi}(K^{[j+m-n]},B(E^\perp)^{[n-m]}).
	\end{equation}
	Thus, the pushforward defines a linear map
	\begin{equation}
		{P_E}_*:\operatorname{Val}_j(\R^n)
		\longrightarrow\operatorname{Val}_{j+m-n}(E).
	\end{equation}
	
	The same construction extends to Minkowski valuations by applying the pushforward to their support functions.
	
	\begin{definition}
		Let $1\leq m\leq n-1$ and $E\in\operatorname{Gr}_m(\R^n)$. For a continuous, translation invariant Minkowski valuation $\Phi:\K^n\to\K^n$, its pushforward with respect to $P_E$ is defined by
		\begin{equation}\label{eq:pushforward_minkowski}
			h_{({P_E}_*\Phi)(K)}(u)
			:=\frac{1}{\kappa_{n-m}(n-m)!}
			\left.\frac{d^{n-m}}{dt^{n-m}}\right|_{t=0^+}
			h_{\Phi(K+tB(E^\perp))}(u),
		\end{equation}
		for $K\in\K^m(E)$ and $u\in E\cap\Sp^{n-1}$.
	\end{definition}
	
	The fact that the right-hand side of \eqref{eq:pushforward_minkowski} defines a support function follows from~\cite[Corollary~4.3]{ParapatitsSchuster2012Steiner}. Consequently, ${P_E}_*\Phi$ is a continuous, translation invariant Minkowski valuation on $E$. Moreover, the pushforward intertwines linear isometries of $E$, so that
	\begin{equation}
		{P_E}_*:\MVal_j(\R^n)\longrightarrow\MVal_{j+m-n}(E)
	\end{equation}
	whenever $j\geq n-m$.
	
	We now examine how this operation acts on generating functions. Recall that Schuster and Wannerer~\cite{SchusterWannerer2018Generalized} and Dorrek~\cite{Dorrek2017Endomorphisms} established the following representation theorem.
	
	\begin{theorem}[\cite{SchusterWannerer2018Generalized,Dorrek2017Endomorphisms}]
		\label{thm:MVal_j_rep_old}
		Let $1\leq j\leq n-1$ and $\Phi\in\MVal_j(\R^n)$. Then there exists a unique centered, zonal function $f\in L^1(\Sp^{n-1})$ such that
		\begin{equation}\label{eq:MVal_j_rep}
			h_{\Phi K}=S_j(K,\cdot)*f,
			\qquad K\in\K^n.
		\end{equation}
		Moreover, $\Delta_{\Sp}f$ and $\square_n f$ are finite signed Radon measures on $\Sp^{n-1}$, where $\square_n=\mathrm{Id}+\frac{1}{n-1}\Delta_{\Sp}$.
	\end{theorem}
	
	The convolution in \eqref{eq:MVal_j_rep} is initially understood in a weak sense. Throughout the remainder of this section, $f$ denotes the centered generating function of the Minkowski valuation under consideration, and $\bar f$ its zonal profile. We use $\square_n$ for the spherical operator corresponding to the one-dimensional operator $\Box_n$ introduced in the introduction.
	
	To understand the effect of the pushforward on $f$, we use the following projection identity for mixed volumes, which follows from~\cite[Theorem~5.3.1]{Schneider2014}. For $K_1,\ldots,K_m\in\K^n$ and $C\in\K^{n-m}(E^\perp)$,
	\begin{equation}\label{eq:mixed_vol_projection}
		\binom{n}{m}V(K_1,\ldots,K_m,C^{[n-m]})
		=V_{n-m}(C)V_E(P_EK_1,\ldots,P_EK_m).
	\end{equation}
	As a consequence, we obtain an explicit formula for the pushforward of valuations represented by continuous functions against area measures.
	
	\begin{proposition}\label{prop:pushforward_area_measure}
		Let $2\leq j\leq n-1$, let $g\in C(\Sp^{n-1})$, and let $n-j+1\leq m\leq n-1$ and $E\in\operatorname{Gr}_m(\R^n)$. If
		\begin{equation}
			\varphi(K)=\int_{\Sp^{n-1}}g(u)\,dS_j(K,u),
			\qquad K\in\K^n,
		\end{equation}
		then
		\begin{equation}\label{eq:pushforward_area_measure}
			({P_E}_*\varphi)(K)
			=\frac{n}{m}\frac{\binom{j}{n-m}}{\binom{n}{n-m}}
			\int_{E\cap\Sp^{n-1}}g(u)\,dS_{j+m-n}^E(K,u),
			\qquad K\in\K^m(E).
		\end{equation}
	\end{proposition}
	
	\begin{proof}
		By linearity and uniform approximation, it suffices to consider the case $g=h_L$ for some $L\in\K^n$. Then
		\begin{equation}
			\varphi(K)=nV(K^{[j]},L,B^{[n-j-1]}).
		\end{equation}
		By polynomiality of mixed volumes,
		\begin{equation}
			\varphi(K+tB(E^\perp))
			=n\sum_{i=0}^j\binom{j}{i}t^{j-i}
			V(K^{[i]},L,B(E^\perp)^{[j-i]},B^{[n-j-1]}).
		\end{equation}
		For $K\in\K^m(E)$, the definition of the pushforward and \eqref{eq:mixed_vol_projection} therefore yield
		\begin{align*}
			({P_E}_*\varphi)(K)
			&=\frac{n}{\kappa_{n-m}}\binom{j}{n-m}
			V(K^{[j+m-n]},L,B(E^\perp)^{[n-m]},B^{[n-j-1]})\\
			&=\frac{n\binom{j}{n-m}}{\binom{n}{n-m}}
			V_E(K^{[j+m-n]},P_EL,B(E)^{[n-j-1]})\\
			&=\frac{n}{m}\frac{\binom{j}{n-m}}{\binom{n}{n-m}}
			\int_{E\cap\Sp^{n-1}}h_{P_EL}(u)\,dS_{j+m-n}^E(K,u).
		\end{align*}
		Since $h_{P_EL}$ is the restriction of $h_L$ to $E\cap\Sp^{n-1}$, the assertion follows.
	\end{proof}
	
	The preceding proposition shows that the pushforward acts on the representing function essentially by restriction to the lower-dimensional sphere. For Minkowski valuations, the corresponding statement takes the following form.
	
	\begin{theorem}\label{thm:pushforward_gen_fct}
		Let $2\leq j\leq n-1$ and $\Phi\in\MVal_j(\R^n)$, and let $f$ denote its centered generating function. Suppose that $n-j+1\leq m\leq n-1$ and $E\in\operatorname{Gr}_m(\R^n)$ contains $e_n$. Then the generating function of ${P_E}_*\Phi$ agrees, up to the addition of a zonal linear function, with
		\begin{equation}\label{eq:pushforward_generating_function}
			\frac{n}{m}\frac{\binom{j}{n-m}}{\binom{n}{n-m}}\,
			f|_{E\cap\Sp^{n-1}}.
		\end{equation}
		Equivalently, writing $d=j+m-n$, we have
		\begin{equation}
			h_{({P_E}_*\Phi)(K)}
			=\frac{n}{m}\frac{\binom{j}{n-m}}{\binom{n}{n-m}}\,
			S_d^E(K,\cdot)*_E(f|_{E\cap\Sp^{n-1}}),
			\qquad K\in\K^m(E),
		\end{equation}
		where the convolution is understood in the weak sense.
	\end{theorem}
	
	In particular, choosing $m=n-j+1$ transforms a Minkowski valuation of degree $j\geq2$ into a Minkowski endomorphism, while its generating function retains the same zonal profile, up to multiplication by a positive constant and the addition of a linear function. This reduction in dimension is the key to the regularity estimates that follow.
	
	\subsection{Regularity and integrability}
	\label{subsec:regularity-integrability}
	
	A first improvement in the regularity of generating functions was obtained in~\cite{BraunerOrtega2025MeanSection}, where it was shown that $f$ is locally Lipschitz away from the poles and that $\nabla_{\Sp}f\in L^1(\Sp^{n-1};\R^n)$. A key ingredient is an identity relating the first derivative of a zonal function to the measure defined by its spherical Laplacian. More precisely, if $g\in L^1(\Sp^{m-1})$ is zonal and $\Delta_{\Sp}g$ is a finite signed measure, then
	\begin{equation}\label{eq:Laplacian_sph_cap}
		(\Delta_{\Sp}g)\bigl(\{u\in\Sp^{m-1}:\ip{e_m}{u}>t\}\bigr)
		=-\omega_{m-1}(1-t^2)^{\frac{m-1}{2}}\bar g'(t)
	\end{equation}
	for almost every $t\in(-1,1)$; see~\cite[Lemma~3.8]{BraunerOrtega2025MeanSection}.
	
	Combining this identity with the pushforward operation gives substantially sharper estimates. Indeed, the reduction to a Minkowski endomorphism in dimension $n-j+1$ allows us to replace the exponent $(n-1)/2$ in \eqref{eq:Laplacian_sph_cap} by $(n-j)/2$. This improves the control of the derivatives of $\bar f$ and, consequently, of its behavior near the poles.
	
	\begin{theorem}\label{thm:regularity_bar_f_Phi}
		Let $1\leq j\leq n-1$ and $\Phi\in\MVal_j(\R^n)$, and let $f$ be its centered generating function. Then $\bar f$ is locally Lipschitz on $(-1,1)$, and
		\begin{equation}\label{eq:regularity_bar_f_Phi:BV}
			(1-t^2)^{\frac{n-j}{2}}\bar f'(t)
			\in\operatorname{BV}([-1,1]).
		\end{equation}
		In particular, there exists $C_\Phi\geq0$ such that
		\begin{equation}\label{eq:regularity_bar_f_Phi:f}
			|\bar f(t)|\leq
			\begin{cases}
				C_\Phi(1-t^2)^{-\frac{n-j-2}{2}},
				&1\leq j\leq n-3,\\[2mm]
				C_\Phi\bigl(1+|\log(1-t^2)|\bigr),
				&j=n-2,\\[2mm]
				C_\Phi,
				&j=n-1,
			\end{cases}
		\end{equation}
		for all $t\in(-1,1)$. Furthermore, the distribution
		\begin{equation}\label{eq:regularity_bar_f_Phi:square}
			(1-t^2)^{\frac{n-j-2}{2}}\,\Box_{n-j+1}\bar f
		\end{equation}
		is a finite signed Radon measure on $(-1,1)$.
	\end{theorem}
	
	\begin{proof}
		Set $m=n-j+1$ and choose an $m$-dimensional subspace $E\subseteq\R^n$ containing $e_n$. If $j\geq2$, the pushforward $(P_E)_*\Phi$ is a Minkowski endomorphism on $E$, and by Theorem~\ref{thm:pushforward_gen_fct} its generating function agrees, up to the addition of a zonal linear function, with a positive multiple of $f|_{E\cap\Sp^{n-1}}$. For $j=1$, we simply take $E=\R^n$ and apply Theorem~\ref{thm:MVal_j_rep_old} directly. In either case,
		\begin{equation}
			\Delta_{\Sp(E)}(f|_{\Sp(E)})
			\quad\text{and}\quad
			\square_m(f|_{\Sp(E)})
		\end{equation}
		are finite signed Radon measures on $\Sp(E)=E\cap\Sp^{n-1}$.
		
		Let $\nu$ denote the pushforward of $\Delta_{\Sp(E)}(f|_{\Sp(E)})$ under the map $u\mapsto\ip{e_n}{u}$. Since the restriction to $\Sp(E)$ has the same zonal profile $\bar f$, identity \eqref{eq:Laplacian_sph_cap}, now applied in dimension $m$, gives
		\begin{equation}\label{eq:pushforward_laplacian_identity}
			\nu((t,1])
			=-\omega_{m-1}(1-t^2)^{\frac{m-1}{2}}\bar f'(t)
		\end{equation}
		for almost every $t\in(-1,1)$. The tail function $t\mapsto\nu((t,1])$ has bounded variation, and hence
		\begin{equation}
			(1-t^2)^{\frac{n-j}{2}}\bar f'(t)
			\in\operatorname{BV}([-1,1]).
		\end{equation}
		In particular, there exists $C_\Phi\geq0$ such that
		\begin{equation}\label{eq:regularity_bar_f_Phi:derivative}
			|\bar f'(t)|
			\leq C_\Phi(1-t^2)^{-\frac{n-j}{2}}
		\end{equation}
		for almost every $t\in(-1,1)$.
		
		Since $\bar f$ is locally Lipschitz by~\cite{BraunerOrtega2025MeanSection}, integration yields
		\begin{equation}
			|\bar f(t)|
			\leq |\bar f(0)|
			+C_\Phi\int_0^{|t|}(1-s^2)^{-\frac{n-j}{2}}\,ds.
		\end{equation}
		The integral is uniformly bounded when $j=n-1$, has logarithmic growth when $j=n-2$, and is bounded by a constant multiple of $(1-t^2)^{-(n-j-2)/2}$ when $j\leq n-3$. This proves \eqref{eq:regularity_bar_f_Phi:f}.
		
		Finally, the same reduction in dimension gives the assertion concerning the second-order operator. Indeed, for every $\psi\in C_c^\infty(-1,1)$,
		$$
		\left\langle
		(1-t^2)^{\frac{m-3}{2}}
		\Box_m\bar f,\psi
		\right\rangle
		=
		\frac{1}{\omega_{m-1}}
		\int_{\Sp(E)}
		\psi(\ip{e_n}{u})\,
		d\bigl[\square_m(f|_{\Sp(E)})\bigr](u).
		$$
		Since $\square_m(f|_{\Sp(E)})$ is a finite signed measure, the right-hand side is bounded by a constant multiple of $\|\psi\|_\infty$. Thus the distribution in \eqref{eq:regularity_bar_f_Phi:square} defines a finite signed Radon measure, completing the proof.
	\end{proof}
	
	The centered normalization of $f$ is relevant for the pointwise estimates above, whose constants depend on the choice of generating function.
	
	The preceding theorem has an important consequence: the generating function is integrable not only with respect to spherical Lebesgue measure, but also with respect to the $j$th area measure of every convex body. In particular, the weak convolution appearing in the representation theorem admits a proper integral interpretation. We now establish the estimate announced in Lemma~\ref{lem:generating-profile-integrability}.
	
	\begin{theorem}\label{thm:gen_fct_integrable}
		Let $1\leq j\leq n-1$ and $\Phi\in\MVal_j(\R^n)$, and let $f$ be its centered generating function. Then $|\bar f|\in\mathscr D^{n-j-1}$. Moreover, there exists $C_{\bar f}\geq0$ such that
		\begin{equation}\label{eq:gen_fct_integrable}
			\int_{\Sp^{n-1}}
			|\bar f(\ip{u}{v})|\,dS_j(K,v)
			\leq C_{\bar f}V_j(K)
		\end{equation}
		for every $K\in\K^n$ and $u\in\Sp^{n-1}$. In particular, the convolution representation \eqref{eq:MVal_j_rep} is given by an absolutely convergent Lebesgue integral.
	\end{theorem}
	
	\begin{proof}
		It suffices to consider $u=e_n$, since the general case follows by rotation. Set $\alpha=n-j-1$. The estimates in \eqref{eq:regularity_bar_f_Phi:f}, together with the defining endpoint conditions of $\mathscr D^\alpha$, imply that $|\bar f|\in\mathscr D^\alpha$ and that
		\begin{equation}
			\bar g=T_\alpha|\bar f|\in C[-1,1],
			\qquad
			\norm{g}_\infty\leq C_{\bar f}.
		\end{equation}
		Indeed, the weighted expressions defining $T_\alpha$ are bounded in each of the three cases of \eqref{eq:regularity_bar_f_Phi:f}.
		
		By the zonal Hadwiger representation for $\mathscr D^\alpha$ (see~\cite{Knoerr2024Zonal,Brauner2024a}), the function $|\bar f|$ determines an $\operatorname{SO}(n-1)$-invariant valuation $\varphi\in\operatorname{Val}_j(\R^n)$ through
		\begin{equation}
			\varphi(K)=\int_{\Sp^{n-1}}|f(v)|\,dS_j(K,v),
		\end{equation}
		where the integral is initially interpreted as a principal-value integral. Since the integrand is nonnegative, monotone convergence shows that it is in fact a proper integral.
		
		On the other hand, the same valuation has the representation
		\begin{equation}
			\varphi(K)
			=\int_{\Sp^{n-1}}g(v)\,
			dS(K^{[j]},B(e_n^\perp)^{[n-j-1]};v).
		\end{equation}
		Using $B(e_n^\perp)\subseteq B$ and the monotonicity of mixed volumes, we obtain
		\begin{align}
			|\varphi(K)|
			&\leq n\norm{g}_\infty
			V(K^{[j]},B(e_n^\perp)^{[n-j-1]},B)
			\notag\\
			&\leq n\norm{g}_\infty
			V(K^{[j]},B^{[n-j]})
			\notag\\
			&=\frac{n\kappa_{n-j}}{\binom nj}
			\norm{g}_\infty V_j(K).
			\label{eq:zonal_val_estimate_g}
		\end{align}
		The bound on $\norm{g}_\infty$ gives \eqref{eq:gen_fct_integrable}. Since the original convolution representation agrees with the integral whenever the latter is well-defined, the proof is complete.
	\end{proof}
	
	This proves Lemma~\ref{lem:generating-profile-integrability} and justifies the ordinary integral representations used in Theorems~\ref{thm:hadwiger-classification} and~\ref{thm:monotone-classification}. The estimate also extends immediately to convolutions with finite signed measures.
	
	\begin{corollary}\label{cor:gen_fct_convolution_integrable}
		Let $1\leq j\leq n-1$ and $\Phi\in\MVal_j(\R^n)$, and let $f$ be its centered generating function. For every $\mu\in\mathcal M(\Sp^{n-1})$ and $K\in\K^n$,
		\begin{equation}
			\int_{\Sp^{n-1}}
			|(\mu*f)(v)|\,dS_j(K,v)
			\leq C_{\bar f}\norm{\mu}_{\mathrm{TV}}V_j(K).
		\end{equation}
	\end{corollary}
	
	\begin{proof}
		By Theorem~\ref{thm:gen_fct_integrable} and Tonelli's theorem,
		$$
		\int_{\Sp^{n-1}}\int_{\Sp^{n-1}}
		|\bar f(\ip{u}{v})|
		\,d|\mu|(u)\,dS_j(K,v)
		\leq C_{\bar f}\norm{\mu}_{\mathrm{TV}}V_j(K).
		$$
		The assertion follows from the triangle inequality.
	\end{proof}

	\section{Monotonicity and weak monotonicity}
	\label{sec:monotonicity}
	
	A Minkowski valuation $\Phi\in\MVal(\R^n)$ is monotone if and only if, for every pair of convex bodies $K\subseteq L$, the difference $h_{\Phi L}-h_{\Phi K}$ is nonnegative. Since translating a convex body amounts to adding a linear function to its support function, weak monotonicity is equivalent to requiring that this difference be bounded from below by a linear function, possibly depending on $K$ and $L$.
	
	Accordingly, we call a function $f\in C(\Sp^{n-1})$
	\emph{weakly positive} if there exists a vector $z\in\R^n$ such that $f(u)\geq \pair{z}{u}$ for all $u\in\Sp^{n-1}$. The following lemma characterizes weak positivity in terms of integration against centered measures.
	
	\begin{lem}\label{lem:w_pos_iff}
		A function $f\in C(\Sp^{n-1})$ is weakly positive if and only if for every centered Borel measure $\mu$ on $\Sp^{n-1}$,
		\[
		\int_{\Sp^{n-1}} f(u)\, d\mu(u) \geq 0.
		\]
	\end{lem}
	\begin{proof}
		Clearly, if $f$ is weakly positive, then the integral of $f$ against any centered Borel measure is nonnegative.
		For the converse direction, denote by $\mathcal{C}\subseteq C(\Sp^{n-1})$ the closed convex cone of weakly positive functions $g\in C(\Sp^{n-1})$. If $f\notin \mathcal{C}$, then the Hahn--Banach separation theorem and Riesz representation theorem imply that there exists a signed Radon measure $\mu$ on $\Sp^{n-1}$ such that
		\begin{equation*}
			\int_{\Sp^{n-1}} f(v)\, d\mu(v)
			<  \int_{\Sp^{n-1}} g(v)\, d\mu(v)\qquad \text{for all }g\in\mathcal{C}.
		\end{equation*}
		Since $\mathcal{C}$ contains all positive functions, $\mu$ must be positive, and since $\mathcal{C}$ contains all linear functions, $\mu$ must be centered. Choosing $g=0$ shows that the integral of $f$ with respect to $\mu$ is strictly negative.
	\end{proof}
	
	To apply Lemma~\ref{lem:w_pos_iff} in the context of Minkowski
	valuations, observe that every $\Phi\in\MVal(\R^n)$ gives rise to
	a real-valued valuation $\varphi\in\Val(\R^n)$ defined by
	\[
	\varphi(K)=h_{\Phi K}(e_n), \qquad K\in\K^n.
	\]
	By the rotation equivariance of $\Phi$, the valuation $\varphi$
	is invariant under rotations fixing $e_n$. We call such valuations
	\emph{zonal}. For a zonal valuation $\varphi\in\Val(\R^n)$ and
	$u\in\Sp^{n-1}$, we write
	\[
	\varphi^u(K)=\varphi(R_u^{-1}K), \qquad K\in\K^n,
	\]
	where $R_u\in\operatorname{SO}(n)$ is any rotation satisfying
	$R_ue_n=u$. By zonality, this definition is independent of the
	choice of $R_u$. In particular, for the valuation associated with
	$\Phi$ above, we have $\varphi^u(K)=h_{\Phi K}(u)$.
	
	Given a signed Radon measure $\mu$ on $\Sp^{n-1}$, we define the
	\emph{convolution} of $\mu$ with a zonal valuation $\varphi$
	as the valuation $\mu\ast\varphi\in\Val(\R^n)$ given by
	\begin{equation}\label{eq:w-mon-and-centered-meas}
		(\mu\ast\varphi)(K)
		= \int_{\Sp^{n-1}}\varphi^u(K)\,d\mu(u),
		\qquad K\in\K^n.
	\end{equation}
	
	We call a zonal valuation $\varphi\in\Val(\R^n)$
	\emph{weakly monotone} if, for every pair of convex bodies
	$K\subseteq L$, the function
	\[
	u\longmapsto \varphi^u(L)-\varphi^u(K)
	\]
	is weakly positive. In particular, a Minkowski valuation
	$\Phi\in\MVal(\R^n)$ is weakly monotone if and only if its
	associated zonal valuation is weakly monotone.
	
	The following characterization of weak monotonicity is an
	immediate consequence of Lemma~\ref{lem:w_pos_iff}.

	\begin{lem}\label{lem:w-mon-and-centered-meas}
		A zonal valuation $\varphi\in\Val(\R^n)$ is weakly monotone if and only if for every centered Borel measure $\mu$ on $\Sp^{n-1}$, the valuation $\mu\ast\varphi$
		is monotone.
	\end{lem}
	\begin{proof}
		By Lemma~\ref{lem:w_pos_iff}, $\varphi$ is weakly monotone
		if and only if, for every pair of convex bodies $K\subseteq L$
		and every centered finite Borel measure $\mu$ on $\Sp^{n-1}$,
		\[
		0 \leq \int_{\Sp^{n-1}}
		\big(\varphi^u(L)-\varphi^u(K)\big)\,d\mu(u)
		= (\mu\ast\varphi)(L)-(\mu\ast\varphi)(K).
		\]
		This is precisely the monotonicity of $\mu\ast\varphi$
		for every such measure $\mu$.
	\end{proof}

	\subsection{Mollification}
	\label{subsec:mollification}
	
	The convolution introduced above also allows us to approximate
	zonal valuations by valuations with smooth generating functions
	while preserving both monotonicity and weak monotonicity. To this end, let $(\eta_\delta)_{\delta>0}$ be a family of
	nonnegative, smooth zonal functions on $\Sp^{n-1}$ satisfying
	\[
	\int_{\Sp^{n-1}}\eta_\delta(u)\,du=1
	\qquad\text{and}\qquad
	\supp\eta_\delta\subseteq
	\{u\in\Sp^{n-1}:\norm{u-e_n}<\delta\}.
	\]
	Identifying $\eta_\delta$ with the measure having density
	$\eta_\delta$ with respect to spherical Lebesgue measure, we call
	$\eta_\delta\ast\varphi$ the \emph{mollification} of a zonal
	valuation $\varphi\in\Val(\R^n)$
	
	\begin{proposition}\label{prop:mollification}
		If $\varphi\in\Val(\R^n)$ is zonal, then so is its mollification
		$\eta_\delta\ast\varphi$, which converges to $\varphi$ in
		$\Val(\R^n)$ as $\delta\to 0$. 
		
		Moreover, if $f_j$ is the centered generating function of the
		homogeneous component $\varphi_j$ of degree $1\leq j\leq n-1$,
		then the centered generating function of $\eta_\delta\ast\varphi_j$
		is the smooth function $\eta_\delta\ast f_j$, which converges
		to $f_j$ in $L^1(\Sp^{n-1})$ and locally uniformly away from
		the poles.
	\end{proposition}
	
	The proof of Proposition~\ref{prop:mollification} relies on standard
	properties of spherical convolution and is included in the appendix
	for completeness.
	
	Since $\eta_\delta$ is nonnegative, mollification preserves nonnegativity and monotonicity. It also preserves weak monotonicity, as spherical convolution with $\eta_\delta$ maps linear functions to linear functions. Finally, mollification preserves convexity, since convolution with a nonnegative zonal function maps support
	functions to support functions~\cite[Lemma~3.3(a)]{Schuster2007Convolutions}.

	\subsection{Differential monotonicity criteria }
	\label{subsec:monotonicity-criteria}
	
	We now turn to the geometric meaning of the differential inequalities
	in Theorem~\ref{thm:smooth-weak-convexity} and their connection with
	monotonicity and weak monotonicity.
	
	Throughout this subsection, we fix $1\leq j\leq n-1$ and denote by
	$\varphi_f$ the valuation given by
	\[
	\varphi_f(K)=\int_{\Sp^{n-1}} f(u)\,dS_j(K,u),
	\qquad K\in\K^n,
	\]
	whenever the integral is well defined.
	
	
	Our starting point is the following characterization of monotonicity
	due to Colesanti, Hug and Saorín Gómez, which holds without any
	symmetry assumptions on $f$. As before, we denote by $D^2f$ the
	Hessian of the $1$-homogeneous extension of $f$.
	
	\begin{theorem}[{\cite{Colesanti2017e}}]
		\label{thm:Colesanti_monotonicity_crit}
		Let $1\leq j\leq n-1$ and $f\in C^2(\Sp^{n-1})$. Then
		$\varphi_f$ is monotone if and only if, for every
		$u\in\Sp^{n-1}$, the sum of any $n-j$ eigenvalues of
		$D^2f(u)|_{u^\perp}$, counted with multiplicity, is nonnegative.
	\end{theorem}    
	
	To study weak monotonicity, it will be convenient to express the
	eigenvalue condition in Theorem~\ref{thm:Colesanti_monotonicity_crit}
	as a family of inequalities that are linear in the Hessian.
	To this end, we recall the following immediate consequence of
	\emph{Ky Fan's maximum principle}~\cite{Fan1949}.
	
	\begin{lem}\label{lem:matrix_sum_of_k_EVs_nonnegative}
		Let $A\in\R^{n\times n}$ be a symmetric matrix and $1\leq k\leq n$.
		The sum of any $k$ eigenvalues of $A$, counted with multiplicity,
		is nonnegative if and only if
		\[
		\tr(P_E A)\geq 0
		\]
		for every $k$-dimensional subspace $E\subseteq\R^n$, where
		$P_E$ denotes the orthogonal projection onto $E$.
	\end{lem}
	
	The following integral identity shows that, when $c=0$, the second
	differential inequality in Theorem~\ref{thm:smooth-weak-convexity}
	already implies the first.
	
	\begin{lem}\label{lem:A_1_box_integral}
		Let $1\leq j\leq n-1$ and let $f\in C^2(\Sp^{n-1})$ be zonal
		with profile $\bar f$. Then, for every $t\in(-1,1)$ and either
		choice of sign,
		\begin{equation}\label{eq:A_1_box_integral}
			\frac{(1-t^2)^{\frac{n-j}{2}}}{n-j}(\A_1\bar f)(t)
			= \int_t^{\pm 1} s(1-s^2)^{\frac{n-j-2}{2}}
			(\Box_{n-j+1}\bar f)(s)\,ds.
		\end{equation}
		In particular, if $\Box_{n-j+1}\bar f\geq 0$ on $(-1,1)$,
		then $\A_1\bar f\geq 0$ on $(-1,1)$.
	\end{lem}
	
	\begin{proof}
		A direct computation gives
		\[
		\frac{1}{n-j}\frac{d}{dt}
		\left((1-t^2)^{\frac{n-j}{2}}(\A_1\bar f)(t)\right)
		= -t(1-t^2)^{\frac{n-j-2}{2}}
		(\Box_{n-j+1}\bar f)(t).
		\]
		Since $\A_1\bar f$ is bounded, integrating from $t$ to either
		endpoint yields~\eqref{eq:A_1_box_integral}. The last assertion
		follows by choosing the upper integration limit to be $1$ for
		$t\geq 0$ and $-1$ for $t<0$.
	\end{proof} 
	
	The linearity of the trace allows us to bring monotonicity and
	weak monotonicity into a common framework.
	
	\begin{lem}\label{lem:trace_monotonicity}
		Let $1\leq j\leq n-1$ and let $f\in C^2(\Sp^{n-1})$ be zonal.
		For $u\in\Sp^{n-1}$ and an $(n-j)$-dimensional subspace
		$E\subseteq u^\perp$, define
		\[
		F_{u,E}(v)=\frac{1}{n-j}\tr\bigl(P_E D^2f^v(u)\bigr),
		\qquad v\in\Sp^{n-1}.
		\]
		Then $\varphi_f$ is monotone if and only if every $F_{u,E}$
		is nonnegative, and weakly monotone if and only if every
		$F_{u,E}$ is weakly positive.
	\end{lem}
	
	\begin{proof}
		Let $\mu$ be a finite Borel measure on $\Sp^{n-1}$.
		By Fubini's theorem, $\mu\ast\varphi_f=\varphi_{\mu\ast f}$.
		Hence, by Theorem~\ref{thm:Colesanti_monotonicity_crit} and
		Lemma~\ref{lem:matrix_sum_of_k_EVs_nonnegative}, the valuation
		$\mu\ast\varphi_f$ is monotone if and only if
		\[
		\frac{1}{n-j}\tr\bigl(P_E D^2(\mu\ast f)(u)\bigr)
		= \int_{\Sp^{n-1}} F_{u,E}(v)\,d\mu(v) \geq 0
		\]
		for every $u$ and $E$, where the equality follows by
		differentiation under the integral.
		
		Taking $\mu=\delta_v$ yields the first assertion, since
		$\delta_v\ast\varphi_f=\varphi_f^v$ and rotations preserve
		monotonicity.
		
		By Lemma~\ref{lem:w-mon-and-centered-meas}, $\varphi_f$ is
		weakly monotone if and only if the above inequality holds
		for every centered measure $\mu$ and every $u$ and $E$.
		Since each $F_{u,E}$ is continuous, the second assertion
		follows from Lemma~\ref{lem:w_pos_iff}.
	\end{proof}
	
	We can now characterize monotonicity and weak monotonicity of
	zonal valuations with $C^2$ generating functions in terms of
	their generating profiles. In doing so, we recover the differential
	inequalities appearing in Theorem~\ref{thm:smooth-weak-convexity}.
	
	\begin{theorem}\label{thm:monotonicity_crit_smooth}
		Let $1 \leq j\leq n-1$ and $f\in C^2(S^{n-1})$ be zonal.
		\begin{enumerate}[label=\upshape(\roman*)]
			\item \label{thm:monotonicity_crit_smooth:mon}
			The valuation $\varphi_f$ is monotone if and only if
			\begin{equation*}
				(\square_{n-j+1}\bar{f})(t)\geq 0 \qquad\text{for all }t\in (-1,1).
			\end{equation*}
			\item \label{thm:monotonicity_crit_smooth:w_mon}
			For $j>1$, the valuation $\varphi_f$ is weakly monotone if and only if there exists some constant $c\in\R$ such that
			\begin{equation*}
				(\A_1 \bar{f})(t)\geq ct,
				\qquad
				(\square_{n-j+1}\bar{f})(t)\geq ct \qquad\text{for all }t\in (-1,1).
			\end{equation*}
			For $j=1$, the same characterization
			holds with the first inequality omitted.
		\end{enumerate} 
	\end{theorem}
	
	\begin{proof}
		Let $u$, $E$, and $F_{u,E}$ be as in
		Lemma~\ref{lem:trace_monotonicity}. Recall that, for
		$v\in\Sp^{n-1}$ and $t=\ip{u}{v}\in(-1,1)$, the Hessian
		of the $1$-homogeneous extension of the zonal function
		$f^v$ is given by
		\[
		D^2f^v(u)
		=(\A_1\bar f)(t)P_{u^\perp}
		+\bar f''(t)\bigl(P_{u^\perp}v\otimes P_{u^\perp}v\bigr),
		\]
		see~\cite[(5.3)]{OrtegaMorenoSchuster2021FixedPoints}. Writing $v=tu+\sqrt{1-t^2}\,w$, where $w\in u^\perp$ is
		a unit vector, and setting $\lambda=\norm{P_Ew}^2$, we obtain
		\begin{align*}
			F_{u,E}(v) =\frac{1}{n-j}\tr\bigl(P_E D^2f^v(u)\bigr)
			&=(\A_1\bar f)(t)
			+\frac{1-t^2}{n-j}\lambda\bar f''(t)\\
			&=(1-\lambda)(\A_1\bar f)(t)
			+\lambda(\Box_{n-j+1}\bar f)(t).
		\end{align*}
		Since $\lambda\in[0,1]$, we have expressed $F_{u,E}(v)$
		as a convex combination of $(\A_1\bar f)(t)$ and
		$(\Box_{n-j+1}\bar f)(t)$. Observe that, when $j=1$,
		we have $E=u^\perp$ and hence $\lambda=1$.
		
		In view of Lemma~\ref{lem:trace_monotonicity}, it remains
		to determine when the functions $F_{u,E}$ are nonnegative
		or weakly positive in terms of the profile $\bar f$.
		
		$(i)$ Suppose that $\varphi_f$ is monotone. Then
		$F_{u,E}$ is nonnegative, and taking $w\in E$ yields
		$\Box_{n-j+1}\bar f\geq 0$ on $(-1,1)$.
		
		Conversely, by Lemma~\ref{lem:A_1_box_integral}, the inequality
		$\Box_{n-j+1}\bar f\geq 0$ implies $\A_1\bar f\geq 0$.
		Consequently, every $F_{u,E}$ is nonnegative, including at
		$v=\pm u$ by continuity. Hence, $\varphi_f$ is monotone.
		
		$(ii)$ For weak monotonicity, the key observation is that
		if $F_{u,E}$ admits a linear lower bound, then it also admits
		one of the form $v\mapsto c\ip{u}{v}$ for some $c\in\R$.
		
		Indeed, suppose that $\varphi_f$ is weakly monotone.
		By Lemma~\ref{lem:trace_monotonicity}, for fixed $u$ and $E$,
		there exists a vector $z\in\R^n$ such that
		\[
		F_{u,E}(v)\geq\ip{z}{v}
		\qquad\text{for every }v\in\Sp^{n-1}.
		\]
		Since replacing $w$ by $-w$ leaves $\lambda$ unchanged,
		averaging this inequality over the two points
		$tu\pm\sqrt{1-t^2}\,w$ gives
		\[
		(1-\lambda)(\A_1\bar f)(t)
		+\lambda(\Box_{n-j+1}\bar f)(t)
		\geq ct,
		\qquad c=\ip{z}{u}.
		\]
		Taking $w\in E$ yields $(\Box_{n-j+1}\bar f)(t)\geq ct$.
		If $j>1$, we may also choose $w\in u^\perp\cap E^\perp$,
		which gives $(\A_1\bar f)(t)\geq ct$ with the same constant $c$.
		
		Conversely, suppose that the stated differential inequalities
		hold for some $c\in\R$. The convex combination above then yields
		\[
		F_{u,E}(v)\geq c\ip{u}{v}
		\qquad\text{for every }v\in\Sp^{n-1},
		\]
		where the inequality at $v=\pm u$ follows by continuity.
		Thus, every $F_{u,E}$ is weakly positive, and
		Lemma~\ref{lem:trace_monotonicity} completes the proof.
	\end{proof}
	
	\subsubsection{Non-smooth monotonicity criteria}
	\label{subsubsec:nonsmooth-monotonicity}
	
	We now turn to generating functions that are no longer assumed to
	be of class $C^2$. A natural approach is to interpret the differential
	inequalities in Theorem~\ref{thm:monotonicity_crit_smooth} in the
	sense of distributions on $(-1,1)$. However, test functions compactly
	supported in $(-1,1)$ do not detect contributions concentrated at
	the poles.
	
	To account for such contributions, we recall the weighted weak
	formulation from the introduction. For $\bar f\in\mathscr D^{n-j-1}$
	and $c\in\R$, we write $(\Box_{n-j+1}\bar f)(t)\geq ct$ on
	$[-1,1]$ if
	\begin{equation}\label{eq:classification-weighted-box}
		\int_{-1}^1 \bar f(t)(\Box_{n-j+1}\psi)(t)
		(1-t^2)^{\frac{n-j-2}{2}}\,dt
		\geq c\int_{-1}^1 t\psi(t)
		(1-t^2)^{\frac{n-j-2}{2}}\,dt
	\end{equation}
	for every nonnegative $\psi\in C^\infty[-1,1]$.
	
	The following lemma relates this formulation to the distributional
	inequalities on $(-1,1)$. Its first assertion extends the last
	assertion of Lemma~\ref{lem:A_1_box_integral} to the non-smooth
	setting. Its second assertion shows that, in the presence of the
	corresponding lower bound for $\A_1\bar f$, the differential
	inequality for $\Box_{n-j+1}\bar f$ extends to the closed interval.
	
	\begin{lem}\label{lem:weak_ODIs_iff}
		Let $1\leq j\leq n-1$ and let
		$\bar f\in\mathscr D^{n-j-1}$.
		\begin{enumerate}[label=\upshape(\roman*)]
			\item If $\Box_{n-j+1}\bar f\geq0$ on $[-1,1]$,
			then $\A_1\bar f\geq0$ in $\mathcal D'(-1,1)$.
			
			\item If, for some $c\in\R$,
			\begin{equation}\label{eq:weak_ODIs_iff}
				(\A_1\bar f)(t)\geq ct,
				\qquad
				(\Box_{n-j+1}\bar f)(t)\geq ct
				\qquad\text{in }\mathcal D'(-1,1),
			\end{equation}
			then $(\Box_{n-j+1}\bar f)(t)\geq ct$ on $[-1,1]$.
		\end{enumerate}
	\end{lem}
	
	\begin{proof}
		$(i)$ Let $\eta\in C_c^\infty(-1,1)$ be nonnegative
		and consider the nonnegative test function
		$\psi\in C^\infty[-1,1]$ given by
		\[
		\psi(t)=t\int_0^t
		\frac{\eta(s)}{(1-s^2)^{\frac{n-j}{2}}}\,ds.
		\]
		A direct computation gives
		\[
		(n-j)(1-t^2)^{\frac{n-j-2}{2}}
		(\Box_{n-j+1}\psi)(t)
		=2\eta(t)+t\eta'(t).
		\]
		Consequently, by~\eqref{eq:classification-weighted-box},
		\begin{align*}
			\langle\A_1\bar f,\eta\rangle
			&=\int_{-1}^1\bar f(t)
			\bigl(2\eta(t)+t\eta'(t)\bigr)\,dt\\
			&=(n-j)\int_{-1}^1\bar f(t)
			(\Box_{n-j+1}\psi)(t)
			(1-t^2)^{\frac{n-j-2}{2}}\,dt\geq0.
		\end{align*}
		
		$(ii)$ Suppose that \eqref{eq:weak_ODIs_iff} holds.
		Since both differences on the right-hand side of
		\[
		\frac{1-t^2}{n-j}\bar f''(t)
		=\bigl((\Box_{n-j+1}\bar f)(t)-ct\bigr)
		-\bigl((\A_1\bar f)(t)-ct\bigr)
		\]
		are locally finite nonnegative measures, $\bar f'$ has
		locally bounded variation and $\bar f$ is locally Lipschitz.
		
		Let $\psi\in C^\infty[-1,1]$ be nonnegative. Integrating
		by parts and using the second inequality in
		\eqref{eq:weak_ODIs_iff}, we obtain, for almost every
		$-1<a<0<b<1$,
		\begin{align*}
			&\int_a^b\bigl(\bar f(t)(\Box_{n-j+1}\psi)(t)
			-ct\psi(t)\bigr)(1-t^2)^{\frac{n-j-2}{2}}\,dt\\
			&\qquad\geq\frac{1}{n-j}
			\left[(1-t^2)^{\frac{n-j}{2}}
			\bigl(\bar f(t)\psi'(t)-\bar f'(t)\psi(t)\bigr)
			\right]_a^b.
		\end{align*}
		Since $\bar f(t)-t\bar f'(t)\geq ct$ almost everywhere
		and $a<0<b$, the right-hand side is bounded from below by
		\[
		\frac{1}{n-j}
		\left[(1-t^2)^{\frac{n-j}{2}}
		\left(\bar f(t)\psi'(t)
		-\left(\frac{\bar f(t)}{t}-c\right)\psi(t)\right)
		\right]_a^b.
		\]
		This expression tends to zero as $a\to-1$ and $b\to1$,
		since $\bar f\in\mathscr D^{n-j-1}$. The same assumption
		ensures that the integrand on the left-hand side is
		integrable. Passing to the limit therefore yields
		\eqref{eq:classification-weighted-box}.
	\end{proof}
	
	We can now extend Theorem~\ref{thm:monotonicity_crit_smooth}
	to the non-smooth setting. As in the smooth case, the distinction
	between monotonicity and weak monotonicity lies in the lower bounds
	imposed on the differential operators. The preceding lemma allows
	us to formulate both criteria in terms of the weighted inequality
	on $[-1,1]$, together with an additional first-order inequality
	in the weakly monotone case when $j>1$.
	
	\begin{theorem}\label{thm:monotonicity_crit_nonsmooth}
		Let $1\leq j\leq n-1$ and let $f\in L^1(\Sp^{n-1})$
		be zonal with profile $\bar f\in\mathscr D^{n-j-1}$.
		Let $\varphi_f\in\Val_j(\R^n)$ be the zonal valuation
		associated with $\bar f$. For $j\leq n-2$, its defining
		integral is understood in the principal value sense, that is,
		\[
		\varphi_f(K)=\lim_{r\to1^-}
		\int_{\{u\in\Sp^{n-1}:\,|\ip{u}{e_n}|\leq r\}}
		\bar f(\ip{u}{e_n})\,dS_j(K,u),
		\qquad K\in\K^n.
		\]
		For $j=n-1$, we use the ordinary integral over the
		entire sphere, since $\bar f\in\mathscr D^0=C[-1,1]$.
		Then the following hold:
		\begin{enumerate}[label=\upshape(\roman*)]
			\item $\varphi_f$ is monotone if and only if
			\[
			(\Box_{n-j+1}\bar f)(t)\geq0
			\qquad\text{on }[-1,1].
			\]
			
			\item For $j>1$, $\varphi_f$ is weakly monotone
			if and only if there exists a constant $c\in\R$
			such that
			\[
			(\A_1\bar f)(t)\geq ct
			\qquad\text{in }\mathcal D'(-1,1)
			\]
			and
			\[
			(\Box_{n-j+1}\bar f)(t)\geq ct
			\qquad\text{on }[-1,1].
			\]
			For $j=1$, the same characterization holds with
			the first inequality omitted.
		\end{enumerate}
	\end{theorem}
	\begin{proof}
		We prove both assertions simultaneously, taking $c=0$ in
		the monotone case. Recall that, by
		Proposition~\ref{prop:mollification}, a zonal valuation
		is (weakly) monotone if and only if all its mollifications
		are (weakly) monotone. In particular, both properties are
		preserved under $L^1(\Sp^{n-1})$ convergence of generating
		functions, since mollification with a fixed smooth kernel
		turns $L^1$ convergence into uniform convergence.
		
		We first prove necessity. Let $\bar f_\delta$ denote the
		profile of $f_\delta=\eta_\delta\ast f$. By
		Theorem~\ref{thm:monotonicity_crit_smooth}, there exist
		constants $c_\delta\in\R$ such that
		\[
		(\Box_{n-j+1}\bar f_\delta)(t)\geq c_\delta t
		\]
		and, for $j>1$, also $(\A_1\bar f_\delta)(t)\geq c_\delta t$.
		In the monotone case, we may take $c_\delta=0$.
		
		Testing the first inequality against two nonzero nonnegative
		test functions supported in $(-1,0)$ and $(0,1)$, respectively,
		shows that the constants $c_\delta$ are bounded, since
		$\bar f_\delta\to\bar f$ locally uniformly on $(-1,1)$.
		Passing to a subsequence, we may therefore assume that
		$c_\delta\to c$ for some $c\in\R$.
		
		For $j>1$, passing to the limit in both distributional
		inequalities and applying Lemma~\ref{lem:weak_ODIs_iff}$(ii)$
		gives the desired conclusion. For $j=1$, the convergence
		of $f_\delta$ to $f$ in $L^1(\Sp^{n-1})$ allows us to
		pass directly to the limit in~\eqref{eq:classification-weighted-box}.
		
		Conversely, suppose first that $j>1$. In view of
		Lemma~\ref{lem:weak_ODIs_iff}$(i)$, we have in either case
		\[
		(\A_1\bar f)(t)\geq ct,
		\qquad
		(\Box_{n-j+1}\bar f)(t)\geq ct
		\qquad\text{in }\mathcal D'(-1,1).
		\]
		Fix $0<r<1$ and let $\rho_\eps$ be a standard even mollifier
		supported in $(-\eps,\eps)$, where $\eps<(1-r)/2$.
		Consider the smooth profiles
		\[
		\bar f_{r,\eps}(t)
		=\int_{\R}\bar f(rt+s)\rho_\eps(s)\,ds.
		\]
		Writing $x=rt+s$, a direct computation gives
		\begin{align*}
			\Box_{n-j+1}\bigl(\bar f(r\,\cdot+s)\bigr)(t)
			&=(1-\lambda)(\A_1\bar f)(x)\\
			&\quad+\lambda(\Box_{n-j+1}\bar f)(x)
			+s\bar f'(x),
		\end{align*}
		where $\lambda=r^2(1-t^2)/(1-x^2)\in[0,1]$.
		The corresponding identity for $\A_1$ is obtained by
		setting $\lambda=0$.
		
		As observed in the proof of Lemma~\ref{lem:weak_ODIs_iff},
		$\bar f$ is locally Lipschitz. Thus, integrating against
		$\rho_\eps$ and using its evenness, we obtain
		\[
		(\A_1\bar f_{r,\eps})(t)\geq crt-C_r\eps,
		\qquad
		(\Box_{n-j+1}\bar f_{r,\eps})(t)\geq crt-C_r\eps,
		\]
		where $C_r$ is a Lipschitz constant of $\bar f$ on
		$[-(1+r)/2,(1+r)/2]$. Hence, by
		Theorem~\ref{thm:monotonicity_crit_smooth}, the valuation
		generated by the profile $\bar f_{r,\eps}+C_r\eps$ is
		weakly monotone, and monotone when $c=0$.
		
		Letting $\eps\to0$, the profiles converge uniformly to
		$\bar f_r(t)=\bar f(rt)$. Moreover, since
		$\bar f\in\mathscr D^{n-j-1}$,
		\[
		|\bar f_r(t)|(1-t^2)^{\frac{n-3}{2}}
		\leq C(1-t^2)^{\frac{j-2}{2}},
		\]
		with $C$ independent of $r$. Dominated convergence therefore
		gives $f_r\to f$ in $L^1(\Sp^{n-1})$ as $r\to1$, proving
		the assertion.
		
		Finally, for $j=1$, spherical cylindrical coordinates show
		that \eqref{eq:classification-weighted-box} is equivalent to
		\[
		\square_n f(u)\geq c\ip{e_n}{u}
		\qquad\text{in }\mathcal D'(\Sp^{n-1}).
		\]
		Since spherical convolution commutes with $\square_n$,
		preserves nonnegativity, and maps linear functions to
		linear functions, the corresponding inequality holds for
		$f_\delta$ with some constant $c_\delta$, which vanishes
		when $c=0$. The conclusion now follows from
		Theorem~\ref{thm:monotonicity_crit_smooth} by letting
		$\delta\to0$.
	\end{proof}
	
	\subsection{Homogeneous decomposition}
	\label{subsec:homogeneous-decomposition}
	
	So far, we have characterized monotonicity and weak
	monotonicity of homogeneous zonal valuations in terms
	of their generating profiles. To extend these results
	to arbitrary zonal valuations, we need to understand
	how both properties behave under homogeneous decomposition.
	
	By McMullen's decomposition theorem~\cite{McMullen1977,McMullen1980},
	every valuation $\varphi\in\Val(\R^n)$ admits a unique
	decomposition $\varphi=\varphi_0+\cdots+\varphi_n$, where $\varphi_j\in\Val_j(\R^n)$. If $\varphi$ is zonal, uniqueness implies that each
	of its homogeneous components is also zonal.
	
	The following theorem of Bernig and Fu shows that
	monotonicity passes to the homogeneous components
	without any symmetry assumptions.
	
	\begin{theorem}[{\cite[Theorem~2.12]{BernigFu2011}}]
		\label{thm:monotonicity_homogeneous_comps}
		If $\varphi\in\Val(\R^n)$ is monotone, then so is
		each of its homogeneous components $\varphi_j$,
		$1\leq j\leq n$.
	\end{theorem}
	
	Combining this result with the characterization of weak
	monotonicity in Lemma~\ref{lem:w-mon-and-centered-meas},
	we obtain the corresponding statement for zonal valuations.
	
	\begin{proposition}\label{prop:w-monotonicity_homogeneous_comps}
		If a zonal valuation $\varphi\in\Val(\R^n)$ is weakly
		monotone, then so is each of its homogeneous components
		$\varphi_j$, $1\leq j\leq n$.
	\end{proposition}
	
	\begin{proof}
		Let $\mu$ be a centered finite Borel measure on $\Sp^{n-1}$.
		Since $\varphi$ is weakly monotone,
		Lemma~\ref{lem:w-mon-and-centered-meas} implies that
		$\mu\ast\varphi$ is monotone. Convolution with $\mu$
		is linear and preserves homogeneity, so
		\[
		\mu\ast\varphi
		=\mu\ast\varphi_0+\cdots+\mu\ast\varphi_n
		\]
		is the homogeneous decomposition of $\mu\ast\varphi$.
		By Theorem~\ref{thm:monotonicity_homogeneous_comps},
		$\mu\ast\varphi_j$ is monotone for every $1\leq j\leq n$.
		Since $\mu$ was arbitrary, a second application of
		Lemma~\ref{lem:w-mon-and-centered-meas} shows that each
		$\varphi_j$, $1\leq j\leq n$, is weakly monotone.
	\end{proof}

	\begin{remark}\label{rem:pushforward-homogeneous-components}
		For zonal valuations we can show directly, without invoking
		\cite[Theorem~2.12]{BernigFu2011}, that monotonicity and weak
		monotonicity pass to the homogeneous components.
		By Proposition~\ref{prop:mollification}, we may assume that
		the components of degrees $1,\ldots,n-1$ have smooth
		generating functions. If $\varphi$ is monotone, set
		$\mu=\delta_{e_n}$. If $\varphi$ is weakly monotone, let
		$\mu$ be any centered finite Borel measure on $\Sp^{n-1}$.
		In either case $\psi=\mu\ast\varphi$ is monotone and
		$\psi_j=\mu\ast\varphi_j$. For $K\subseteq L$, dividing
		$\psi(sL)-\psi(sK)\geq0$ by $s$ and letting $s\to0^+$
		gives monotonicity of $\psi_1$. Dividing by $s^n$ and
		letting $s\to\infty$ gives monotonicity of $\psi_n$.

		Fix $2\leq j\leq n-1$ and choose a subspace $E$ containing
		$e_n$ of dimension $m=n-j+1$, one more than the codegree
		of $\varphi_j$. For $K\in\K^m(E)$, the map
		$C\mapsto\psi(K+C)$ is a valuation on $E^\perp$. Since
		$\dim E^\perp=j-1$, McMullen's theorem gives
		\[
			\bigl((P_E)_*\psi\bigr)(K)
			=\lim_{r\to\infty}
			\frac{\psi(K+rB(E^\perp))}{\kappa_{j-1}r^{j-1}}.
		\]
		Thus $(P_E)_*\psi$ is monotone. Its degree-one component
		$(P_E)_*\psi_j$ is therefore monotone by the same argument
		at $s=0$.

		Let $f=f_{\varphi_j}$ have profile $\bar f$. Then $\psi_j$
		is generated by $g=\mu\ast f$.
		By Proposition~\ref{prop:pushforward_area_measure},
		$(P_E)_*\psi_j$ is generated by a positive multiple of
		$g|_{\Sp(E)}$. Hence
		$\square_E(g|_{\Sp(E)})\geq0$, where
		$\square_E=\mathrm{Id}+\frac{1}{m-1}\Delta_{\Sp(E)}$.
		Indeed, by symmetry of mixed volumes,
		\[
			\int_{\Sp(E)}g\,dS_1^E(K,\cdot)
			=\int_{\Sp(E)}h_K\,\square_E(g|_{\Sp(E)})\,du,
		\]
		and we may compare the support functions $1$ and
		$1+\eps\eta$ for any smooth $\eta\geq0$ and small $\eps>0$.
		When $\mu=\delta_{e_n}$, restriction preserves the profile
		$\bar f$ since $e_n\in E$. We obtain $\Box_m\bar f\geq0$,
		which proves monotonicity of $\varphi_j$ by
		Theorem~\ref{thm:monotonicity_crit_smooth}$(i)$.

		For weak monotonicity it is important to allow $\mu$ to
		charge directions outside $E$. Set $H=E\cap e_n^\perp$.
		Evaluating $\square_E(g|_{\Sp(E)})$ at $e_n$ gives
		\[
			0\leq\int_{\Sp^{n-1}} F_{e_n,H}(v)\,d\mu(v),
			\qquad
			F_{e_n,H}(v)
			=\frac{1}{m-1}\tr\bigl(P_H D^2f^v(e_n)\bigr).
		\]
		By Lemma~\ref{lem:w_pos_iff}, $F_{e_n,H}$ has a linear
		lower bound $v\mapsto\ip{z}{v}$. Averaging over
		$v=te_n\pm\sqrt{1-t^2}\,w$ for a unit vector $w$ in $H$
		and then in $E^\perp$, as in the proof of
		Theorem~\ref{thm:monotonicity_crit_smooth}, yields
		\[
			(\Box_m\bar f)(t)\geq ct,\qquad
			(\A_1\bar f)(t)\geq ct,\qquad c=\ip{z}{e_n}.
		\]
		Theorem~\ref{thm:monotonicity_crit_smooth}$(ii)$ now gives
		weak monotonicity of $\varphi_j$.
	\end{remark}

	\section{Classification results}
	\label{sec:classification}

	We are now in a position to prove our classification theorems
	for monotone and weakly monotone Minkowski valuations. Recall that every Minkowski valuation $\Phi\in\MVal(\R^n)$
	gives rise to a zonal valuation $\varphi\in\Val(\R^n)$ through
	\[
	\varphi(K)=h_{\Phi K}(e_n).
	\]
	As discussed in the introduction, the main obstacle to a
	Hadwiger-type classification of Minkowski valuations is that
	the homogeneous components of $\varphi$ need not themselves
	give rise to Minkowski valuations.
	
	We will see that both monotonicity and weak monotonicity
	allow us to overcome this obstacle. Indeed, by the results of
	the preceding section, each of these properties passes to the
	homogeneous components of $\varphi$. Our convexity results
	then allow us to show that, for every $K\in\K^n$, each of
	the functions
	\[
	u\longmapsto\varphi_j^u(K),
	\qquad 0\leq j\leq n,
	\]
	is a support function. Consequently, the homogeneous
	decomposition of $\varphi$ induces a corresponding decomposition
	of $\Phi$ into a Minkowski sum of homogeneous Minkowski valuations.
	
	\subsection{Weak monotonicity implies convexity}
	\label{subsec:weak-monotonicity-convexity}
	
	We call a zonal valuation $\varphi\in\Val(\R^n)$ \emph{convex}
	if, for every $K\in\K^n$, the function
	\[
	u\longmapsto\varphi^u(K)
	\]
	is the support function of a convex body. Clearly, a necessary
	condition for convexity is that $\varphi(\{0\})\geq0$, since
	$u\mapsto\varphi^u(\{0\})$ is constant. The following theorem
	shows that, within the class of weakly monotone zonal valuations,
	this condition is also sufficient.
	
	\begin{theorem}\label{thm:weak_monotonicity_convexity}
		Let $n\geq3$ and let $\varphi\in\Val(\R^n)$ be a weakly
		monotone zonal valuation satisfying $\varphi(\{0\})\geq0$.
		Then each homogeneous component of $\varphi$ is convex.
		In particular, $\varphi$ is convex.
	\end{theorem}
	
	\begin{proof}
		Consider the homogeneous decomposition
		\[
		\varphi=a_0V_0+\varphi_1+\cdots+\varphi_{n-1}+a_nV_n.
		\]
		By Proposition~\ref{prop:w-monotonicity_homogeneous_comps},
		each component of positive degree is weakly monotone.
		In particular, $a_n\geq0$. Since $a_0=\varphi(\{0\})\geq0$,
		the components of degrees $0$ and $n$ are convex.
		
		Fix $1\leq j\leq n-1$. The mollifications
		$\varphi_{j,\delta}=\eta_\delta\ast\varphi_j$ are weakly
		monotone and, by Proposition~\ref{prop:mollification},
		admit smooth zonal generating functions.
		By Theorem~\ref{thm:monotonicity_crit_smooth}$(ii)$,
		their generating profiles satisfy precisely the
		hypotheses of Theorem~\ref{thm:smooth-weak-convexity}.
		Recall that, for $j=1$, both theorems require only
		the inequality involving $\Box_n$. Consequently,
		each $\varphi_{j,\delta}$ is convex.
		
		For every $K\in\K^n$, Proposition~\ref{prop:mollification}
		gives $\varphi_{j,\delta}^u(K)\to\varphi_j^u(K)$ uniformly
		in $u\in\Sp^{n-1}$ as $\delta\to0$. Since the cone of
		support functions is closed under uniform convergence,
		$\varphi_j$ is convex. The convexity of $\varphi$ follows
		by addition.
	\end{proof}
	
	Consequently, every weakly monotone zonal valuation
	$\varphi\in\Val(\R^n)$ satisfying $\varphi(\{0\})\geq0$
	determines a unique weakly monotone Minkowski valuation
	$\Phi\in\MVal(\R^n)$ through
	\[
	h_{\Phi K}(u)=\varphi^u(K),
	\qquad K\in\K^n,\quad u\in\Sp^{n-1}.
	\]
	Indeed, the valuation property, translation invariance and
	rotation equivariance follow directly from the corresponding
	properties of $\varphi$ and its zonality. Continuity follows
	from the continuity of $\varphi$ and the compactness of
	$\operatorname{SO}(n)$.
	
	Moreover, if $\varphi_0,\ldots,\varphi_n$ are the homogeneous
	components of $\varphi$, the preceding theorem gives a
	decomposition
	\[
	\Phi=\Phi_0+\cdots+\Phi_n,
	\]
	where each $\Phi_j\in\MVal_j(\R^n)$ is weakly monotone and
	satisfies $h_{\Phi_j K}(u)=\varphi_j^u(K)$. Uniqueness follows
	from the uniqueness of McMullen's decomposition.
	\subsection{Weakly monotone Minkowski valuations}
	\label{subsec:weakly-monotone-classification}
	
	Having established that every weakly monotone Minkowski valuation
	admits a decomposition into weakly monotone homogeneous Minkowski
	valuations, it remains to characterize the generating profiles
	of its homogeneous components. This is precisely the connection
	between weak monotonicity and the differential inequalities
	established in the preceding section.
	
	\begin{proof}[Proof of Theorem~\ref{thm:hadwiger-classification}]
		Suppose that $\Phi\in\MVal(\R^n)$ is weakly monotone.
		By the preceding subsection, $\Phi$ admits a unique
		decomposition
		\[
		\Phi=\Phi_0+\cdots+\Phi_n,
		\]
		where each $\Phi_j\in\MVal_j(\R^n)$ is weakly monotone.
		
		The components of degrees $0$ and $n$ are necessarily
		of the form
		\[
		\Phi_0K=a_0B^n
		\qquad\text{and}\qquad
		\Phi_nK=a_nV_n(K)B^n
		\]
		for some constants $a_0,a_n\geq0$.
		
		For $1\leq j\leq n-1$, let
		$\varphi_j(K)=h_{\Phi_j K}(e_n)$ be the associated zonal
		valuation. By the representation theorem for zonal valuations
		\cite{Knoerr2024Zonal} (see also
		\cite[Theorem~1.2]{Brauner2024a}), $\varphi_j$ admits a
		generating profile $\bar f_j\in\mathscr D^{n-j-1}$, unique
		up to addition of a linear function $b_jt$.
		Since $\varphi_j$ is weakly monotone,
		Theorem~\ref{thm:monotonicity_crit_nonsmooth} yields
		$\bar f_j\in\mathscr W^{n-j-1}$.
		
		Moreover, by Lemma~\ref{lem:generating-profile-integrability},
		\[
		h_{\Phi_j K}(u)
		=\int_{\Sp^{n-1}}\bar f_j(\ip{u}{v})\,dS_j(K,v)
		\]
		for every $K\in\K^n$ and $u\in\Sp^{n-1}$, where the integral
		is absolutely convergent. Summing over the homogeneous
		components gives~\eqref{eq:hadwiger-representation}.
		
		Conversely, let $a_0,a_n\geq0$ and
		$\bar f_j\in\mathscr W^{n-j-1}$ for $1\leq j\leq n-1$.
		By the representation theorem for zonal valuations, each
		$\bar f_j$ determines a zonal valuation
		$\varphi_j\in\Val_j(\R^n)$, which is weakly monotone by
		Theorem~\ref{thm:monotonicity_crit_nonsmooth}.
		
		Since $\varphi_j(\{0\})=0$ by homogeneity,
		Theorem~\ref{thm:weak_monotonicity_convexity} shows that
		$\varphi_j$ is convex. Consequently, it determines a weakly
		monotone Minkowski valuation $\Phi_j\in\MVal_j(\R^n)$
		satisfying
		\[
		h_{\Phi_j K}(u)=\varphi_j^u(K)
		=\int_{\Sp^{n-1}}\bar f_j(\ip{u}{v})\,dS_j(K,v),
		\]
		where absolute convergence follows again from
		Lemma~\ref{lem:generating-profile-integrability}.
		
		It follows that the map $\Phi$ defined by
		\[
		\Phi K=a_0B^n+\sum_{j=1}^{n-1}\Phi_jK
		+a_nV_n(K)B^n
		\]
		belongs to $\MVal(\R^n)$ and is weakly monotone, since
		weak monotonicity is preserved under Minkowski addition.
		By construction, its support function is given
		by~\eqref{eq:hadwiger-representation}.
		
		Finally, uniqueness of the homogeneous decomposition
		determines $a_0$, $a_n$ and each $\varphi_j$ uniquely.
		The uniqueness assertion in the representation theorem
		for zonal valuations then determines each $\bar f_j$
		up to addition of a linear function $b_jt$.
	\end{proof}

	\subsection{Monotone Minkowski valuations}
	\label{subsec:monotone-classification}
	
	Since every monotone Minkowski valuation is weakly monotone,
	it remains to determine which of the generating profiles in
	\eqref{eq:hadwiger-representation} give rise to monotone
	Minkowski valuations. As we will see, monotonicity amounts
	to requiring that the constants in the differential inequalities
	defining the generating cones $\mathscr W^\alpha$ can all be
	chosen to be zero.
	
	\begin{proof}[Proof of Theorem~\ref{thm:monotone-classification}]
		Observe first that, by Lemma~\ref{lem:weak_ODIs_iff}$(i)$,
		\[
		\mathscr M^{n-j-1}\subseteq\mathscr W^{n-j-1}
		\qquad\text{for every }1\leq j\leq n-1.
		\]
		In view of Theorem~\ref{thm:hadwiger-classification}, it
		therefore suffices to show that a weakly monotone Minkowski
		valuation $\Phi\in\MVal(\R^n)$ is monotone if and only if
		each of its generating profiles $\bar f_j$ belongs to
		$\mathscr M^{n-j-1}$.
		
		To this end, consider the associated zonal valuation
		$\varphi(K)=h_{\Phi K}(e_n)$ and its homogeneous decomposition
		\[
		\varphi=a_0V_0+\varphi_1+\cdots+\varphi_{n-1}+a_nV_n,
		\]
		where $a_0,a_n\geq0$ and
		\[
		\varphi_j(K)=\int_{\Sp^{n-1}}
		\bar f_j(\ip{e_n}{v})\,dS_j(K,v)
		\]
		for $1\leq j\leq n-1$.
		
		By rotation equivariance, $\Phi$ is monotone if and only if
		$\varphi$ is monotone. Since the components of degrees $0$
		and $n$ are monotone, Theorem~\ref{thm:monotonicity_homogeneous_comps}
		shows that this is equivalent to the monotonicity of
		$\varphi_j$ for every $1\leq j\leq n-1$.
		By Theorem~\ref{thm:monotonicity_crit_nonsmooth}$(i)$,
		this holds precisely when
		\[
		(\Box_{n-j+1}\bar f_j)(t)\geq0
		\qquad\text{on }[-1,1]
		\]
		for every $1\leq j\leq n-1$, that is, when
		$\bar f_j\in\mathscr M^{n-j-1}$.
		
		Absolute convergence and uniqueness follow directly from
		Theorem~\ref{thm:hadwiger-classification}.
	\end{proof}
	\subsection{A mixed volume representation}
	\label{subsec:mixed-volume-representation}
	
	The preceding characterization is analytic in nature, as the
	admissible generating profiles are described by differential
	inequalities. We now show that, in the monotone case, these
	inequalities admit a natural geometric interpretation in terms
	of support functions of convex bodies of revolution.
	
	To this end, recall the integral transform introduced
	in~\cite{Brauner2024a}, defined for $\alpha>0$ by
	\begin{equation}\label{eq:disk-transform}
		(T_\alpha\bar f)(t)
		=(1-t^2)^{\frac{\alpha}{2}}\bar f(t)
		+\alpha t\int_0^t
		\bar f(s)(1-s^2)^{\frac{\alpha-2}{2}}\,ds,
	\end{equation}
	and set $T_0=\operatorname{Id}$. By
	\cite[Proposition~B.2]{Brauner2024a}, the transform $T_\alpha$
	is a bijection from $\mathscr D^\alpha$ onto $C[-1,1]$.
	Moreover, $T_\alpha$ fixes linear functions. The following proposition provides the geometric interpretation
	of the generating cones $\mathscr M^\alpha$.
	
	\begin{proposition}\label{prop:disk-monotone-parametrization}
		Let $0\leq\alpha\leq n-2$ and let
		$\bar f\in\mathscr D^\alpha$. Then
		$\bar f\in\mathscr M^\alpha$ if and only if
		\[
		T_\alpha\bar f=\bar h_M
		\]
		for some convex body of revolution $M$ about $\R e_n$,
		where $h_M(v)=\bar h_M(\ip{e_n}{v})$.
	\end{proposition}
	
	\begin{proof}
		We first show that, for every $\psi\in C^\infty[-1,1]$,
		\begin{align}
			&\int_{-1}^1(T_\alpha\bar f)(t)
			(\Box_2\psi)(t)(1-t^2)^{-\frac12}\,dt
			\notag\\
			&\qquad=(\alpha+1)\int_{-1}^1
			\bar f(t)(\Box_{\alpha+2}\psi)(t)
			(1-t^2)^{\frac{\alpha-1}{2}}\,dt.
			\label{eq:closed-transform-identity}
		\end{align}
		For $\alpha=0$, the identity is immediate. For $\alpha>0$,
		observe that
		\[
		\frac{d}{dt}
		\left(\sqrt{1-t^2}\,(\A_1\psi)(t)\right)
		=-\frac{t}{\sqrt{1-t^2}}(\Box_2\psi)(t).
		\]
		Substituting~\eqref{eq:disk-transform} into the left-hand
		side of~\eqref{eq:closed-transform-identity} and integrating
		by parts, we obtain
		\[
		\int_{-1}^1\bar f(t)
		\bigl((\Box_2\psi)(t)+\alpha(\A_1\psi)(t)\bigr)
		(1-t^2)^{\frac{\alpha-1}{2}}\,dt,
		\]
		which gives the desired identity. The boundary terms vanish
		since the integral in~\eqref{eq:disk-transform} has finite
		limits at both endpoints by the definition of
		$\mathscr D^\alpha$.
		
		Now set $\bar g=T_\alpha\bar f$ and consider the even
		$2\pi$-periodic function $q(\theta)=\bar g(\cos\theta)$.
		By~\eqref{eq:closed-transform-identity} and the substitution
		$t=\cos\theta$, we have
		\[
		\langle q''+q,\psi(\cos\cdot)\rangle
		=2(\alpha+1)\int_{-1}^1
		\bar f(t)(\Box_{\alpha+2}\psi)(t)
		(1-t^2)^{\frac{\alpha-1}{2}}\,dt.
		\]
		Since every smooth even $2\pi$-periodic function is of the
		form $\psi(\cos\cdot)$ for some $\psi\in C^\infty[-1,1]$,
		and $q''+q$ is even, it follows that
		\[
		\bar f\in\mathscr M^\alpha
		\quad\Longleftrightarrow\quad
		q''+q\geq0
		\quad\text{in }\mathcal D'(\Sp^1).
		\]
		By the planar characterization of support functions, the
		latter condition is equivalent to $q$ being the support
		function of a planar convex body symmetric about $\R e_n$.
		Equivalently, $\bar g$ is the support profile of a convex
		body of revolution about $\R e_n$.
	\end{proof}
	
	We can now translate the integral representation in
	Theorem~\ref{thm:monotone-classification} into a mixed volume
	representation. Let $D=B^n\cap e_n^\perp$ and, for
	$u\in\Sp^{n-1}$, write $D_u=B^n\cap u^\perp$.
	
	If $\Phi_j\in\MVal_j(\R^n)$ is monotone, then, by
	Proposition~\ref{prop:disk-monotone-parametrization}, its
	generating profile is of the form
	$\bar f_j=T_{n-j-1}^{-1}\bar h_M$ for some convex body of
	revolution $M$. By the transformation rule in
	\cite[Proposition~4.7]{Brauner2024a} and the integral
	representation of mixed volumes, we obtain
	\begin{align}
		h_{\Phi_j K}(u)
		&=\int_{\Sp^{n-1}}\bar h_M(\ip{u}{v})\,
		dS(K^{[j]},D_u^{[n-j-1]},v)\notag\\
		&=\int_{\Sp^{n-1}}h_{M_u}(v)\,
		dS(K^{[j]},D_u^{[n-j-1]},v)\notag\\
		&=nV(K^{[j]},D_u^{[n-j-1]},M_u).
		\label{eq:monotone-disk-volume}
	\end{align}
	
	The representation~\eqref{eq:monotone-disk-volume} still
	involves the disk $D_u$. The following lemma allows us to
	replace the disk and $M_u$ by repeated copies of a single
	body of revolution, except for a possible projection term.
	
	\begin{lem}\label{lem:disk-repeated-mixed-volume}
		Let $1\leq j\leq n-2$ and let $M$ be a convex body of
		revolution about $\R e_n$. Then there exist a convex body
		of revolution $L$ about $\R e_n$ and a constant $b\geq0$
		such that
		\[
		nV(K^{[j]},D^{[n-j-1]},M)
		=V(K^{[j]},L^{[n-j]})+bV_j(K|e_n^\perp)
		\]
		for every $K\in\K^n$.
	\end{lem}
	
	\begin{proof}
		Suppose first that $M$ is a segment of length $\ell$
		parallel to $e_n$. By the projection formula for mixed
		volumes,
		\begin{align*}
			nV(K^{[j]},D^{[n-j-1]},M)
			&=\ell V_{e_n^\perp}
			\bigl((K|e_n^\perp)^{[j]},D^{[n-j-1]}\bigr)\\
			&=\frac{\ell\kappa_{n-j-1}}{\binom{n-1}{j}}
			V_j(K|e_n^\perp).
		\end{align*}
		Thus, the assertion holds with $L=\{0\}$. If $M$ is a
		translate of $rD$ for some $r>0$, we may simply take
		$L=(nr)^{1/(n-j)}D$ and $b=0$.
		
		It remains to consider the case where $M$ has nonempty
		interior. Set $d=n-j+1$ and choose a $d$-dimensional
		subspace $E$ containing $e_n$. Write $D_E=D\cap E$.
		The mixed area measure
		\[
		nS^E(P_EM,D_E^{[d-2]},\cdot)
		\]
		is centered, zonal, and not concentrated on any great
		subsphere of $\Sp(E)$. Indeed, the latter follows from
		the projection formula for mixed volumes and the fact
		that $P_EM$ has nonempty interior in $E$.
		
		By Minkowski's existence theorem, there exists a convex
		body $L'\subseteq E$ such that
		\begin{equation}\label{eq:lower-dimensional-minkowski}
			S_{d-1}^E(L',\cdot)
			=nS^E(P_EM,D_E^{[d-2]},\cdot).
		\end{equation}
		By uniqueness up to translations, $L'$ may be chosen
		to be a body of revolution about $\R e_n$. Let $L$ be
		the body of revolution in $\R^n$ with the same support
		profile as $L'$.
		
		We now apply the transformation rule in
		\cite[Definition~5.4 and Theorem~5.5]
		{BraunerHofstaetterOrtega2025MixedChristoffel}.
		Since the transformation depends only on the support
		profiles of the reference bodies and their number,
		there exists a common profile $\bar g\in C[-1,1]$ such that
		\begin{align*}
			nV(K^{[j]},L^{[n-j]})
			&=\int_{\Sp^{n-1}}\bar g(\ip{e_n}{v})\,
			dS(K^{[j]},D^{[n-j-1]},v),\\
			dV_E(Q,(L')^{[d-1]})
			&=\int_{\Sp(E)}\bar g(\ip{e_n}{v})\,
			dS^E(Q,D_E^{[d-2]},v)
		\end{align*}
		for every $K\in\K^n$ and $Q\in\K^d(E)$.
		
		On the other hand, by~\eqref{eq:lower-dimensional-minkowski}
		and the symmetry of mixed volumes,
		\begin{align*}
			dV_E(Q,(L')^{[d-1]})
			&=n\int_{\Sp(E)}h_Q(v)\,
			dS^E(P_EM,D_E^{[d-2]},v)\\
			&=n\int_{\Sp(E)}h_M(v)\,
			dS^E(Q,D_E^{[d-2]},v).
		\end{align*}
		Uniqueness in the disk representation
		\cite[Theorem~A]{Brauner2024a} therefore implies that
		$\bar g(t)=n\bar h_M(t)$ up to addition of a linear
		function. Since mixed area measures are centered,
		substituting this identity into the transformation
		formula in $\R^n$ yields
		\[
		V(K^{[j]},L^{[n-j]})
		=nV(K^{[j]},D^{[n-j-1]},M),
		\]
		completing the proof.
	\end{proof}
	
	\begin{proof}[Proof of Corollary~\ref{cor:monotone-mixed-volume}]
		By Proposition~\ref{prop:disk-monotone-parametrization},
		the profiles in Theorem~\ref{thm:monotone-classification}
		are precisely the functions $\bar f_j=T_{n-j-1}^{-1}\bar h_{M_j}$,
		where $M_j$ is a convex body of revolution about $\R e_n$.
		Thus \eqref{eq:monotone-disk-volume} turns
		\eqref{eq:hadwiger-representation} into
		\eqref{eq:monotone-disk-representation} and conversely.
		Since $T_{n-j-1}$ is a bijection fixing linear functions,
		the freedom to add $bt$ to $\bar f_j$ corresponds precisely
		to translating $M_j$ by $be_n$.

		Applying Lemma~\ref{lem:disk-repeated-mixed-volume}
		to each $M_j$, $1\leq j\leq n-2$, and using rotation
		invariance of mixed volumes gives
		\begin{align*}
			h_{\Phi K}(u)
			&=a_0+a_nV_n(K)
			+\sum_{j=1}^{n-1}
			V\bigl(K^{[j]},(L_j)_u^{[n-j]}\bigr)\\
			&\quad+\sum_{j=1}^{n-2}b_jV_j(K|u^\perp),
		\end{align*}
		where $L_{n-1}=nM_{n-1}$.
		
		Conversely, suppose that $\Phi$ admits the
		representation~{\hypersetup{linkcolor=red}\color{red}%
		\eqref{eq:monotone-mixed-representation}}.
		Evaluating at $u=e_n$, we obtain
		\[
		\varphi(K)=a_0+a_nV_n(K)
		+\sum_{j=1}^{n-1}V(K^{[j]},L_j^{[n-j]})
		+\sum_{j=1}^{n-2}b_jV_j(K|e_n^\perp).
		\]
		By the valuation property and monotonicity of mixed
		volumes and intrinsic volumes, $\varphi$ is a monotone
		zonal valuation satisfying $\varphi(\{0\})=a_0\geq0$.
		Hence, Theorem~\ref{thm:weak_monotonicity_convexity}
		shows that $\varphi$ is convex. Since
		$h_{\Phi K}(u)=\varphi^u(K)$, it follows that
		$\Phi\in\MVal(\R^n)$ is monotone.
	\end{proof}
	
	\begin{remark}
		The proof of Lemma~\ref{lem:disk-repeated-mixed-volume}
		clarifies the role of the projection terms in
		Corollary~\ref{cor:monotone-mixed-volume}. For each
		$1\leq j\leq n-2$, we may take $b_j=0$ unless the
		corresponding body of revolution $M_j$ in the disk
		representation is a segment parallel to $e_n$. In the
		latter case, we may take $L_j=\{0\}$ and
		\[
		b_j=\frac{\kappa_{n-j-1}}{\binom{n-1}{j}}V_1(M_j).
		\]
		
		Moreover, these projection terms cannot in general be
		omitted. Indeed, suppose that, for some convex body of
		revolution $L$ about $\R e_n$,
		\[
		V_j(K|e_n^\perp)=V(K^{[j]},L^{[n-j]})
		\]
		for every $K\in\K^n$. Choosing a $j$-dimensional subspace
		$E$ containing $e_n$ and taking $K=B(E)$, the projection
		formula for mixed volumes gives
		\[
		0=V(B(E)^{[j]},L^{[n-j]})
		=\frac{\kappa_j}{\binom{n}{j}}
		V_{n-j}(L|E^\perp).
		\]
		By rotational symmetry, this forces $L$ to be contained
		in the axis of revolution. Since $n-j\geq2$, the mixed
		volume $V(K^{[j]},L^{[n-j]})$ then vanishes identically,
		a contradiction.
		
		In contrast, for $j=n-1$, the projection term is already
		included in the mixed volume representation by taking
		$L_{n-1}$ to be a suitable segment parallel to $e_n$.
	\end{remark}
	
	\subsection{Minkowski valuations of degree \texorpdfstring{$n-1$}{n-1}}
	\label{subsec:degree-n-minus-one}
	
	We have seen that weak monotonicity of a homogeneous zonal
	valuation of positive degree guarantees that it determines a
	Minkowski valuation. It is therefore natural to ask whether,
	conversely, every homogeneous Minkowski valuation in
	$\MVal(\R^n)$ is weakly monotone.
	
	In degree $n-1$, the answer is affirmative. In fact, this
	follows from the symmetry of mixed volumes established by
	Schuster~\cite[Lemma~6.4]{Schuster2007Convolutions} together
	with the characterization of containment up to translation
	in~\cite[Corollary~4.3]{Schuster2007Convolutions}. For
	completeness, we give a direct argument using Minkowski's
	existence theorem.
	
	\begin{proof}[Proof of Corollary~\ref{cor:codegree-one-classification}]
		Let $\Phi\in\MVal_{n-1}(\R^n)$ and let
		$\bar f_\Phi\in\mathscr D^0=C[-1,1]$ be its generating
		profile. Recall that, by Lemma~\ref{lem:w-mon-and-centered-meas},
		it suffices to show that, for every centered finite Borel
		measure $\mu$ on $\Sp^{n-1}$, the valuation
		\[
		K\longmapsto\int_{\Sp^{n-1}}h_{\Phi K}(u)\,d\mu(u)
		\]
		is monotone.
		
		Suppose first that $\mu$ is not concentrated on any great
		subsphere of $\Sp^{n-1}$. By Minkowski's existence theorem,
		there exists a convex body $C\in\K^n$ such that
		$\mu=S_{n-1}(C,\cdot)$. By the convolution representation
		\eqref{eq:MVal_gen_fct}, Fubini's theorem and the integral
		representation of mixed volumes, we obtain
		\begin{align*}
			\int_{\Sp^{n-1}}h_{\Phi K}(u)\,d\mu(u)
			&=\int_{\Sp^{n-1}}\int_{\Sp^{n-1}}
			\bar f_\Phi(\ip{u}{v})\,
			dS_{n-1}(K,v)\,dS_{n-1}(C,u)\\
			&=\int_{\Sp^{n-1}}\int_{\Sp^{n-1}}
			\bar f_\Phi(\ip{u}{v})\,
			dS_{n-1}(C,u)\,dS_{n-1}(K,v)\\
			&=\int_{\Sp^{n-1}}h_{\Phi C}(v)\,dS_{n-1}(K,v)\\
			&=nV(K^{[n-1]},\Phi C).
		\end{align*}
		Since mixed volumes are monotone in each argument, the
		desired monotonicity follows.
		
		For an arbitrary centered finite Borel measure $\mu$,
		applying the preceding argument to
		$\mu+\eps S_{n-1}(B^n,\cdot)$ and letting $\eps\to0$
		gives the same conclusion. Thus, every
		$\Phi\in\MVal_{n-1}(\R^n)$ is weakly monotone.
		
		The characterization of $\MVal_{n-1}(\R^n)$ in terms of
		the generating cone $\mathscr W^0$, as well as the
		uniqueness of the generating profile up to addition of
		a linear function, now follows directly from
		Theorem~\ref{thm:hadwiger-classification} and the uniqueness
		of the homogeneous decomposition.
	\end{proof}
	
	\subsection{Convexity does not imply weak monotonicity}
	\label{subsec:convexity-counterexample}
	
	The preceding result shows that, in degree $n-1$, convexity
	and weak monotonicity are equivalent for zonal valuations.
	The situation is markedly different in lower degrees.
	In degree one, Dorrek~\cite{Dorrek2017Endomorphisms}
	constructed even Minkowski endomorphisms that fail to be
	weakly monotone, thereby disproving a conjecture of Schuster.
	
	A key ingredient in Dorrek's construction was a classical
	estimate of Firey on the concentration of area measures in
	spherical caps. A recent refinement of this estimate by
	Brauner, Hofst\"atter, and Ortega-Moreno
	\cite[Corollary~5.10]{BraunerHofstaetterOrtega2025MixedChristoffel}
	allows us to extend Dorrek's result to all intermediate degrees.
	
	Indeed, combining this estimate with the generalized Cauchy
	projection formula, we obtain
	\begin{equation}\label{eq:Firey_improved}
		S_j(K,\{v\in\Sp^{n-1}:|\ip{u}{v}|\geq s\})
		\leq\frac{(1-s^2)^{\frac{n-j-1}{2}}}{s}
		S_j(K,\Sp^{n-1})
	\end{equation}
	for every $1\leq j\leq n-2$, $K\in\K^n$, $u\in\Sp^{n-1}$
	and $s\in(0,1)$.
	
	\begin{theorem}\label{thm:existence-non-w-monotone}
		Let $1\leq j\leq n-2$. For every $a>1$ sufficiently
		close to $1$, the zonal function $f$ with profile
		\[
		\bar f(t)=1+at^2
		\]
		generates a smooth and even Minkowski valuation
		$\Phi\in\MVal_j(\R^n)$ that is not weakly monotone.
	\end{theorem}
	
	\begin{proof}
		Choose $s\in(0,1)$ sufficiently close to $1$ so that
		\[
		\frac{(1-s^2)^{\frac{n-j-1}{2}}}{s}\leq\frac12
		\]
		and let $1<a<2/(1+s^2)$.
		
		We first show that $f$ generates a Minkowski valuation.
		For every $K\in\K^n$ and $u\in\Sp^{n-1}$, it follows
		from~\eqref{eq:Firey_improved} that
		\begin{align*}
			\int_{\Sp^{n-1}}\ip{u}{v}^2\,dS_j(K,v)
			&\leq s^2 S_j(K,\Sp^{n-1})\\
			&\quad +(1-s^2)S_j(K,\{v:|\ip{u}{v}|\geq s\})\\
			&\leq \frac{1+s^2}{2}S_j(K,\Sp^{n-1}).
		\end{align*}
		Hence, for every unit vector $\xi\in u^\perp$, the
		Hessian formula for zonal functions yields
		\begin{align*}
			&\ip{\xi}{D^2(S_j(K,\cdot)\ast f)(u)\xi}\\
			&\qquad=\int_{\Sp^{n-1}}
			\bigl(1-a\ip{u}{v}^2+2a\ip{\xi}{v}^2\bigr)
			\,dS_j(K,v)\\
			&\qquad\geq
			\left(1-a\frac{1+s^2}{2}\right)
			S_j(K,\Sp^{n-1})\geq0.
		\end{align*}
		Consequently, $S_j(K,\cdot)\ast f$ is a support
		function for every $K\in\K^n$, and thus $f$ generates
		a smooth and even Minkowski valuation
		$\Phi\in\MVal_j(\R^n)$.
		
		Finally, a direct computation gives
		\[
		(\Box_{n-j+1}\bar f)(t)
		=1-at^2+\frac{2a}{n-j}(1-t^2),
		\]
		which tends to $1-a<0$ as $t\to\pm1$.
		Hence, there exists no $c\in\R$ such that
		$$(\Box_{n-j+1}\bar f)(t)\geq ct$$ for every
		$t\in(-1,1)$. By
		Theorem~\ref{thm:monotonicity_crit_smooth},
		$\Phi$ is not weakly monotone.
	\end{proof}
	
	\appendix
	
	\section{Regularity at the poles}
	\label{app:pole-regularity}
	
	In this appendix, we justify the regularity of the
	tangential vector field introduced in
	Section~\ref{subsec:tangential-vector-field}.
	The only difficulty arises when the great sphere
	$\Sp^{n-1}\cap E$ contains the poles $\pm u$, since
	the spherical $C^2$ regularity of $f$ does not imply
	that $\bar f$ belongs to $C^2[-1,1]$.
	
	\begin{proof}[Proof of Lemma~\ref{lem:pole-extension}]
		Consider the restriction of $f$ to a meridian,
		given by $\psi(\theta)=\bar f(\cos\theta)$.
		Since $f\in C^2(\Sp^{n-1})$ is zonal, we have
		$\psi'(0)=\psi'(\pi)=0$. Consequently, writing
		$t=\cos\theta$, we obtain
		\begin{align*}
			\bar f'(t)
			&=-\frac{\psi'(\theta)}{\sin\theta}
			\longrightarrow-\psi''(0),\\
			(1-t^2)\bar f''(t)
			&=\psi''(\theta)+t\bar f'(t)
			\longrightarrow0
		\end{align*}
		as $\theta\to0$. An analogous argument at
		$\theta=\pi$ shows that $\bar f'$ has finite
		limits at both endpoints and
		\[
		\lim_{t\to\pm1}(1-t^2)\bar f''(t)=0.
		\]
		In particular, $\A_1\bar f$ extends continuously
		to $[-1,1]$.
		
		Fix $E=E_A$. If $u\notin E$, the assertion is
		immediate. Otherwise, recalling
		\eqref{eq:weak-corrected-vector-field}, we have
		\[
		Y_E^c=(\A_1\bar f)(t)Z_E
		+\frac{(n-j)c}{n-j+1}(X_E-tZ_E).
		\]
		Since $X_E$ and $Z_E$ are smooth, it suffices to
		consider the first term.
		
		Let $p\in\{u,-u\}$. As $Z_E(p)=0$, we have
		\[
		\norm{Z_E(v)}=O(\sqrt{1-t^2}),
		\qquad
		\norm{\nabla_E t}=\sqrt{1-t^2}
		\]
		as $v\to p$. The continuity of $\A_1\bar f$
		therefore implies that $(\A_1\bar f)(t)Z_E(v)$
		is differentiable at $p$, with derivative
		$(\A_1\bar f)(\ip{u}{p})\nabla_E Z_E(p)$.
		
		Finally, away from the poles,
		\begin{align*}
			\nabla_E\bigl((\A_1\bar f)(t)Z_E\bigr)
			&=(\A_1\bar f)(t)\nabla_E Z_E\\
			&\quad-t\bar f''(t)Z_E\otimes\nabla_E t.
		\end{align*}
		The norm of the second term is
		$O((1-t^2)|\bar f''(t)|)$, which tends to zero
		as $v\to p$. Hence, the derivative is continuous
		at both poles, completing the proof.
	\end{proof}
	
	\section{The generating function of the pushforward}
	\label{app:pushforward}
	
	In this appendix, we prove
	Theorem~\ref{thm:pushforward_gen_fct}. The main difficulty
	in applying Proposition~\ref{prop:pushforward_area_measure}
	directly is that the generating function of a Minkowski
	valuation may be singular at the poles. To overcome this
	difficulty, we use the representation of zonal valuations
	in terms of mixed area measures with a disk, whose
	generating functions are always continuous.
	
	\begin{proof}[Proof of Theorem~\ref{thm:pushforward_gen_fct}]
		Let $d=j+m-n$ and denote by $D=B^n\cap e_n^\perp$
		and $D_E=B(E)\cap e_n^\perp$ the unit disks in
		$\R^n$ and $E$, respectively. Since $e_n\in E$,
		we have $P_ED=D_E$.
		
		Consider the zonal valuation
		$\varphi\in\Val_j(\R^n)$ given by
		\[
		\varphi(K)=h_{\Phi K}(e_n).
		\]
		By the representation theorem for zonal valuations
		\cite{Knoerr2024Zonal} and the uniqueness of generating
		functions in Theorem~\ref{thm:MVal_j_rep_old}, we may
		take $\bar f\in\mathscr D^{n-j-1}$. Hence, by
		\cite[Proposition~4.7]{Brauner2024a},
		\[
		\varphi(K)
		=\int_{\Sp^{n-1}}g(v)\,
		dS(K^{[j]},D^{[n-j-1]},v),
		\]
		where $g\in C(\Sp^{n-1})$ is the zonal function with
		profile $\bar g=T_{n-j-1}\bar f$.
		
		By multilinearity of mixed area measures and the
		definition of the pushforward, we obtain
		$$
		({P_E}_*\varphi)(K)
		=\frac{\binom{j}{n-m}}{\kappa_{n-m}}
		\int_{\Sp^{n-1}}g(v)dS(K^{[d]},B(E^\perp)^{[n-m]},D^{[n-j-1]},v)
		$$
		for every $K\in\K^m(E)$.
		
		As in the proof of
		Proposition~\ref{prop:pushforward_area_measure},
		the projection identity~\eqref{eq:mixed_vol_projection}
		implies that
		\begin{align*}
			&\int_{\Sp^{n-1}}g(v)\,
			dS(K^{[d]},B(E^\perp)^{[n-m]},D^{[n-j-1]},v)\\
			&\qquad=
			\frac{n\kappa_{n-m}}{m\binom{n}{n-m}}
			\int_{\Sp(E)}g(v)\,
			dS^E(K^{[d]},D_E^{[n-j-1]},v).
		\end{align*}
		Indeed, for $g=h_L$, this follows directly from
		\eqref{eq:mixed_vol_projection} and the identity
		$h_L|_{\Sp(E)}=h_{P_EL}$. The general case follows
		by linearity and uniform approximation.
		
		Consequently,
		\begin{align*}
			h_{({P_E}_*\Phi)(K)}(e_n)
			&=({P_E}_*\varphi)(K)\\
			&=\frac{n}{m}
			\frac{\binom{j}{n-m}}{\binom{n}{n-m}}
			\int_{\Sp(E)}g(v)\,
			dS^E(K^{[d]},D_E^{[m-d-1]},v).
		\end{align*}
		Since $m-d-1=n-j-1$, the disk transform associated
		with the pushforward coincides with the original one.
		In particular,
		\[
		T_{m-d-1}^{-1}\bar g
		=T_{n-j-1}^{-1}\bar g
		=\bar f.
		\]
		Applying \cite[Proposition~4.7]{Brauner2024a} once
		more, now in $E$, we conclude that the generating
		function of ${P_E}_*\Phi$ agrees, up to the addition
		of a zonal linear function, with
		\[
		\frac{n}{m}
		\frac{\binom{j}{n-m}}{\binom{n}{n-m}}\,
		f|_{\Sp(E)}.
		\]
		This completes the proof.
	\end{proof}
	
	\section{Mollification of zonal valuations}
	\label{app:mollification}
	
	We conclude by establishing the approximation properties
	of the mollification of zonal valuations used in the proof
	of the non-smooth monotonicity criteria.
	
	\begin{proof}[Proof of Proposition~\ref{prop:mollification}]
		By the zonality of $\eta_\delta$, the valuation
		$\eta_\delta\ast\varphi$ is invariant under rotations
		fixing $e_n$ and is therefore zonal. Moreover,
		\begin{align*}
			|(\eta_\delta\ast\varphi)(K)-\varphi(K)|
			&\leq\int_{\Sp^{n-1}}\eta_\delta(u)
			|\varphi^u(K)-\varphi(K)|\,du\\
			&\leq\sup_{\norm{u-e_n}<\delta}
			|\varphi^u(K)-\varphi(K)|.
		\end{align*}
		Since $(u,K)\mapsto\varphi^u(K)$ is continuous,
		the right-hand side tends to zero uniformly on
		compact subsets of $\K^n$. Thus,
		$\eta_\delta\ast\varphi\to\varphi$ in $\Val(\R^n)$
		as $\delta\to0$.
		
		Now let $1\leq j\leq n-1$ and let $f_j$ be the
		centered generating function of $\varphi_j$.
		For every convex body $K$ of class $C^2_+$,
		the area measure $S_j(K,\cdot)$ has a continuous
		density with respect to spherical Lebesgue measure.
		Hence, since $f_j\in L^1(\Sp^{n-1})$, Fubini's
		theorem yields
		\begin{align*}
			(\eta_\delta\ast\varphi_j)(K)
			&=\int_{\Sp^{n-1}}\eta_\delta(u)
			\int_{\Sp^{n-1}}\bar f_j(\ip{u}{v})
			\,dS_j(K,v)\,du\\
			&=\int_{\Sp^{n-1}}(\eta_\delta\ast f_j)(v)
			\,dS_j(K,v).
		\end{align*}
		By commutativity of spherical convolution of zonal
		functions,
		\begin{align*}
			(\eta_\delta\ast f_j)(v)
			&=\int_{\Sp^{n-1}}\eta_\delta(u)
			\bar f_j(\ip{u}{v})\,du\\
			&=\int_{\Sp^{n-1}}f_j(u)
			\bar\eta_\delta(\ip{u}{v})\,du.
		\end{align*}
		The second expression shows that
		$\eta_\delta\ast f_j$ is smooth, while the first
		shows that it is centered, being an average of
		rotations of $f_j$. By continuity in $K$, the
		preceding representation therefore extends to
		every $K\in\K^n$. This identifies
		$\eta_\delta\ast f_j$ as the centered generating
		function of $\eta_\delta\ast\varphi_j$.
		
		Finally, by the continuity of rotations in
		$L^1(\Sp^{n-1})$,
		\[
		\norm{\eta_\delta\ast f_j-f_j}_{L^1}
		\leq\int_{\Sp^{n-1}}\eta_\delta(u)
		\norm{f_j^u-f_j}_{L^1}\,du
		\longrightarrow0.
		\]
		Since $\bar f_j$ is continuous on $(-1,1)$ and
		\[
		|\ip{u}{v}-\ip{e_n}{v}|
		\leq\norm{u-e_n},
		\]
		the first expression for $\eta_\delta\ast f_j$
		also gives locally uniform convergence to $f_j$
		away from the poles.
	\end{proof}
	
	\section{Polar cap estimates and fixed points}
	\label{app:fixed-points}
	
	In this appendix, we explore some further consequences
	of the regularity results established in
	Section~\ref{sec:regularity-generating-function},
	which are of independent interest.
	
	In~\cite{BraunerOrtega2025MeanSection}, we established
	the local uniqueness of Euclidean balls as fixed points
	of even, weakly monotone Minkowski valuations of degree
	greater than one. A key ingredient in the proof was a
	quantitative estimate on the behavior of their generating
	functions near the poles.
	
	We show that the improved regularity obtained in
	Theorem~\ref{thm:regularity_bar_f_Phi} allows us to
	extend these estimates to arbitrary homogeneous
	Minkowski valuations. As a consequence, we can remove
	the assumption of weak monotonicity from the
	aforementioned local uniqueness result.
	
	\subsection{Polar cap estimates}
	\label{subsec:polar-cap-estimates}
	
	For $v\in\Sp^{n-1}$ and $\theta\in(0,\pi)$, let
	\[
	\operatorname{Cap}(v,\theta)
	=\{u\in\Sp^{n-1}:\ip{u}{v}\geq\cos\theta\}
	\]
	denote the spherical cap of radius $\theta$ centered
	at $v$. We first establish quantitative estimates
	for the integrals of generating functions and their
	spherical gradients over small polar caps, as well as
	for the total variation of the measures $\Delta_{\Sp}f$
	and $\square_n f$.
	
	\begin{proposition}\label{prop:cap_estimates_gen_fct}
		Let $1\leq j\leq n-1$ and $\Phi\in\MVal_j(\R^n)$,
		and let $f$ be its centered generating function.
		There exists a constant $C_\Phi>0$ such that, for
		every $\theta\in(0,\pi/2)$,
		\begin{equation}\label{eq:cap_estimates_gen_fct:f}
			\int_{\operatorname{Cap}(\pm e_n,\theta)}
			|f(u)|\,du
			\leq
			\begin{cases}
				C_\Phi(\sin\theta)^{j+1},
				&j\leq n-3,\\[1mm]
				C_\Phi(\sin\theta)^{n-1}
				(1+|\log\sin\theta|),
				&j=n-2,\\[1mm]
				C_\Phi(\sin\theta)^{n-1},
				&j=n-1,
			\end{cases}
		\end{equation}
		and
		\begin{equation}
			\int_{\operatorname{Cap}(\pm e_n,\theta)}
			|\nabla_{\Sp}f(u)|\,du
			\leq C_\Phi(\sin\theta)^j.
			\label{eq:cap_estimates_gen_fct:nabla_f}
		\end{equation}
		Moreover,
		\begin{align}
			|\Delta_{\Sp}f|
			(\operatorname{Cap}(\pm e_n,\theta))
			&\leq C_\Phi(\sin\theta)^{j-1},
			\label{eq:cap_estimates_gen_fct:Laplace_f}\\
			|\square_n f|
			(\operatorname{Cap}(\pm e_n,\theta))
			&\leq C_\Phi(\sin\theta)^{j-1}.
			\label{eq:cap_estimates_gen_fct:box_f}
		\end{align}
	\end{proposition}
	
	\begin{proof}
		It suffices to consider the north pole. By spherical
		coordinates,
		\[
		\int_{\operatorname{Cap}(e_n,\theta)}|f(u)|\,du
		=\omega_{n-1}\int_0^\theta
		|\bar f(\cos r)|(\sin r)^{n-2}\,dr.
		\]
		Thus, \eqref{eq:cap_estimates_gen_fct:f} follows
		directly from~\eqref{eq:regularity_bar_f_Phi:f}
		and elementary integration. Similarly, using
		\eqref{eq:regularity_bar_f_Phi:derivative},
		\begin{align*}
			\int_{\operatorname{Cap}(e_n,\theta)}
			|\nabla_{\Sp}f(u)|\,du
			&=\omega_{n-1}\int_0^\theta
			|\bar f'(\cos r)|(\sin r)^{n-1}\,dr\\
			&\leq C_\Phi\int_0^\theta(\sin r)^{j-1}\,dr\\
			&\leq C_\Phi(\sin\theta)^j.
		\end{align*}
		
		It remains to establish the second-order estimates.
		For $j=1$, these follow immediately from the
		finiteness of the measures $\Delta_{\Sp}f$ and
		$\square_n f$. We may therefore assume that $j>1$.
		
		Set
		\[
		q(t)=(1-t^2)^{\frac{n-j}{2}}\bar f'(t),
		\qquad
		w(t)=(1-t^2)^{\frac{j-1}{2}}.
		\]
		By Theorem~\ref{thm:regularity_bar_f_Phi},
		$q\in\operatorname{BV}([-1,1])$. Let $\nu$ denote
		the pushforward of $\Delta_{\Sp}f$ under the map
		$u\mapsto\ip{e_n}{u}$. By~\eqref{eq:Laplacian_sph_cap},
		\[
		\nu((t,1])=-\omega_{n-1}w(t)q(t)
		\]
		for almost every $t\in(-1,1)$. Consequently,
		\[
		\nu=\omega_{n-1}D(wq)
		\qquad\text{on }(-1,1),
		\]
		where $D$ denotes the distributional derivative,
		which is a finite signed Radon measure when applied
		to a function of bounded variation.
		Moreover, since $q$ is bounded and $w(1)=0$,
		letting $t\to1^-$ in the preceding identity for
		$\nu((t,1])$ yields $\nu(\{1\})=0$.
		
		By zonality, the pushforward of $|\Delta_{\Sp}f|$
		coincides with $|\nu|$. Indeed, averaging a test
		function over the rotations fixing $e_n$ preserves
		its integral against $\Delta_{\Sp}f$ without
		increasing its supremum norm.     Since $w$ is decreasing on $[0,1]$ and $w(1)=0$,
		the product rule for functions of bounded variation
		yields
		\begin{align*}
			|\Delta_{\Sp}f|(\operatorname{Cap}(e_n,\theta))
			&=\omega_{n-1}|D(wq)|([\cos\theta,1))\\
			&\leq\omega_{n-1}w(\cos\theta)
			\bigl(|Dq|((-1,1))+\norm{q}_\infty\bigr)\\
			&\leq C_\Phi(\sin\theta)^{j-1}.
		\end{align*}
		This proves~\eqref{eq:cap_estimates_gen_fct:Laplace_f}.
		Finally, \eqref{eq:cap_estimates_gen_fct:box_f}
		follows from the identity
		\[
		\square_n f=f+\frac{1}{n-1}\Delta_{\Sp}f
		\]
		together with~\eqref{eq:cap_estimates_gen_fct:f}
		and~\eqref{eq:cap_estimates_gen_fct:Laplace_f}.
	\end{proof}
	
	Observe that the estimate
	in~\eqref{eq:cap_estimates_gen_fct:box_f} is independent
	of the choice of generating function, since $\square_n$
	annihilates linear functions. In particular, it extends
	the corresponding estimate in
	\cite[Theorem~D]{BraunerOrtega2025MeanSection}
	to the entire cone $\MVal_j(\R^n)$.
	
	\subsection{Smoothing properties and multiplier estimates}
	\label{subsec:smoothing-properties}
	
	The behavior of a zonal function near the poles is
	closely related to the smoothing properties of the
	associated spherical convolution operator. More
	precisely, by
	\cite[Theorem~C]{BraunerOrtega2025MeanSection},
	a zonal function $f\in L^1(\Sp^{n-1})$ induces a
	bounded convolution operator from $C(\Sp^{n-1})$
	to $C^2(\Sp^{n-1})$ if and only if $\square_n f$
	is a finite signed measure satisfying
	\begin{equation}\label{eq:smoothing-cap-criterion}
		\int_0^{\pi/2}
		\frac{1}{\theta}
		\left|(\square_n f)
		\bigl(\{u\in\Sp^{n-1}:
		\ip{\pm e_n}{u}>\cos\theta\}\bigr)\right|
		\,d\theta<\infty.
	\end{equation}
	The preceding proposition shows that this condition
	is automatically satisfied by generating functions of
	Minkowski valuations of degree greater than one.
	
	\begin{corollary}\label{cor:f_Phi_convol_trafo_bounded}
		Let $1<j\leq n-1$ and $\Phi\in\MVal_j(\R^n)$,
		and let $f$ be its generating function. Then
		spherical convolution with $f$ defines a bounded
		linear operator
		\[
		C(\Sp^{n-1})\longrightarrow C^2(\Sp^{n-1}),
		\qquad
		\phi\longmapsto\phi\ast f.
		\]
	\end{corollary}
	
	\begin{proof}
		By Proposition~\ref{prop:cap_estimates_gen_fct},
		\[
		\int_0^{\pi/2}
		\frac{|\square_n f|
			(\operatorname{Cap}(\pm e_n,\theta))}
		{\theta}\,d\theta
		\leq C_\Phi\int_0^{\pi/2}
		\theta^{j-2}\,d\theta<\infty,
		\]
		since $j>1$. The assertion follows from
		\eqref{eq:smoothing-cap-criterion}.
	\end{proof}
	
	In geometric terms, the preceding result shows that
	homogeneous Minkowski valuations of degree greater
	than one preserve the class of convex bodies with
	twice continuously differentiable support functions.
	
	\begin{corollary}\label{cor:preservation-C2}
		Let $1<j\leq n-1$ and $\Phi\in\MVal_j(\R^n)$.
		If $K\in\K^n$ has a $C^2$ support function,
		then $\Phi K$ has a $C^2$ support function.
	\end{corollary}
	
	\begin{proof}
		Since $h_K\in C^2(\Sp^{n-1})$, the area measure
		$S_j(K,\cdot)$ is absolutely continuous with
		respect to spherical Lebesgue measure, with
		continuous density
		\[
		s_j(K,u)
		=\binom{n-1}{j}^{-1}
		\sigma_j(D^2h_K(u)|_{u^\perp}),
		\]
		where $\sigma_j$ denotes the $j$th elementary
		symmetric function of the eigenvalues.
		Consequently,
		\[
		h_{\Phi K}=s_j(K,\cdot)\ast f,
		\]
		and the assertion follows from
		Corollary~\ref{cor:f_Phi_convol_trafo_bounded}.
	\end{proof}
	
	The behavior of a zonal measure on small polar caps
	also determines the rate of decay of its spherical
	multipliers. Recall that, for a finite signed zonal
	measure $\mu$, its multiplier of order $k$ is given by
	\[
	a_k^n[\mu]
	=\int_{\Sp^{n-1}}P_k^n(\ip{e_n}{u})\,d\mu(u),
	\]
	where $P_k^n$ denotes the Legendre polynomial of
	dimension $n$ and degree $k$, normalized by
	$P_k^n(1)=1$.
	
	Combining Proposition~\ref{prop:cap_estimates_gen_fct}
	with the multiplier estimates established in
	\cite{BraunerOrtega2025MeanSection}, we obtain the
	following result.
	
	\begin{corollary}\label{cor:multiplier-decay}
		Let $1<j\leq n-1$ and $\Phi\in\MVal_j(\R^n)$,
		and let $f$ be its generating function. Then,
		as $k\to\infty$,
		\[
		a_k^n[\square_n f]
		=
		\begin{cases}
			O(k^{-(j-1)}),
			&2j<n,\\[1mm]
			O(k^{-(j-1)}\log k),
			&2j=n,\\[1mm]
			O(k^{-\frac{n-2}{2}}),
			&2j>n.
		\end{cases}
		\]
		In particular, there exists $\alpha>0$ such that
		\[
		a_k^n[\square_n f]=O(k^{-\alpha}).
		\]
	\end{corollary}
	
	\begin{proof}
		By~\eqref{eq:cap_estimates_gen_fct:box_f}, the
		finite signed zonal measure $\square_n f$ satisfies
		\[
		|\square_n f|
		\bigl(\{u\in\Sp^{n-1}:
		|\ip{e_n}{u}|>\cos\theta\}\bigr)
		\leq C_\Phi\theta^{j-1}.
		\]
		The assertion follows by applying
		\cite[Theorem~4.10]{BraunerOrtega2025MeanSection}
		with exponent $j-1$.
	\end{proof}
	
	\subsection{Local uniqueness of fixed points}
	\label{subsec:local-uniqueness}
	
	We conclude with an application of the preceding
	regularity results to the fixed-point problem for
	Minkowski valuations.
	
	Following~\cite{OrtegaMorenoSchuster2021FixedPoints,
		BraunerOrtega2025MeanSection}, we say that a convex
	body $K\in\K^n$ is a \emph{fixed point} of a Minkowski
	valuation $\Phi$ if
	\[
	\Phi K=\lambda K+x
	\]
	for some $\lambda>0$ and $x\in\R^n$.
	
	Throughout this subsection, we say that Euclidean
	balls are the only fixed points of $\Phi$ in a $C^2$
	neighborhood of the unit ball if there exists $\eps>0$
	such that every fixed point $K$ satisfying
	\[
	\norm{h_{\alpha K+x}-1}_{C^2(\Sp^{n-1})}<\eps
	\]
	for some $\alpha>0$ and $x\in\R^n$ is a Euclidean ball.
	
	The connection between this problem and the regularity
	properties established above is provided by the
	following local uniqueness criterion.
	
	\begin{theorem}[{\cite[Theorem~5.11]
			{BraunerOrtega2025MeanSection}}]
		\label{thm:fixed-point-criterion}
		Let $1<j\leq n-1$ and let $\Phi\in\MVal_j(\R^n)$
		be nontrivial, with generating function $f$.
		Suppose that the following conditions hold.
		\begin{enumerate}[label=\upshape(\roman*)]
			\item The convolution operator
			$\phi\mapsto\phi\ast f$ is bounded from
			$C(\Sp^{n-1})$ to $C^2(\Sp^{n-1})$.
			
			\item There exists $\alpha>0$ such that
			\[
			a_k^n[\square_n f]=O(k^{-\alpha}).
			\]
			
			\item For every $k\geq2$,
			\[
			\frac{a_k^n[\square_n f]}
			{a_0^n[\square_n f]}<\frac1j.
			\]
		\end{enumerate}
		Then Euclidean balls are the only fixed points
		of $\Phi$ in some $C^2$ neighborhood of the
		unit ball.
	\end{theorem}
	
	Corollaries~\ref{cor:f_Phi_convol_trafo_bounded}
	and~\ref{cor:multiplier-decay} show that conditions
	$(i)$ and $(ii)$ are automatically satisfied by every
	$\Phi\in\MVal_j(\R^n)$ of degree $j>1$. Thus, to
	establish local uniqueness, it suffices to verify
	the multiplier inequality in $(iii)$.
	
	In~\cite[Theorem~5.20]{BraunerOrtega2025MeanSection},
	we proved that this inequality holds for every
	even $k\geq2$, without any monotonicity assumption
	on $\Phi$. Hence, we can now remove the
	assumption of weak monotonicity from
	\cite[Corollary~5.21]{BraunerOrtega2025MeanSection}. (In particular, the fact that a slightly different notion of weak monotonicity was used in \cite{BraunerOrtega2025MeanSection} is rendered inconsequential.)
	
	\begin{theorem}\label{thm:fixed-points-even}
		Let $1<j\leq n-1$ and let $\Phi\in\MVal_j(\R^n)$
		be nontrivial and even. Then Euclidean balls are
		the only fixed points of $\Phi$ in some $C^2$
		neighborhood of the unit ball.
	\end{theorem}
	
	\begin{proof}
		Let $f$ be the centered generating function of
		$\Phi$. By the preceding discussion, it suffices
		to verify condition $(iii)$ of
		Theorem~\ref{thm:fixed-point-criterion}.
		
		Since $\Phi$ is even, the uniqueness of its
		centered generating function implies that $f$
		is even. Consequently, $\square_n f$ is an even
		measure and
		\[
		a_k^n[\square_n f]=0
		\]
		for every odd $k$. On the other hand, by
		\cite[Theorem~5.20]{BraunerOrtega2025MeanSection},
		\[
		\frac{a_k^n[\square_n f]}
		{a_0^n[\square_n f]}<\frac1j
		\]
		for every even $k\geq2$. Thus, condition $(iii)$
		holds for every $k\geq2$, and the conclusion
		follows from
		Theorem~\ref{thm:fixed-point-criterion}.
	\end{proof}
	
	\section{Construction of the tangential vector field}
	\label{app:vector-field}
	
	We recover the field $Z_E$ of
	Section~\ref{subsec:tangential-vector-field} from the case
	$j=1$ of Theorem~\ref{thm:smooth-weak-convexity}. In this
	degree the inequality involving $\Box_n$ alone suffices.
	We show that, within a quadratic ansatz, positivity and
	compatibility along the boundaries of the normal cells
	make the resulting divergence decomposition unique.
	
	Fix orthogonal unit vectors $u,\xi$ and a hyperplane $E$
	through the origin. Write $t=\ip{u}{v}$ and $s=\ip{\xi}{v}$
	for $v\in E\cap\Sp^{n-1}$. We first take $c=0$ and recall
	that
	\[
	\ip{\xi}{D^2f^v(u)\xi}
	=(\A_1\bar f)(t)+s^2\bar f''(t).
	\]
	To obtain a divergence of order at most two in $\bar f$,
	we seek a field linear in $\bar f(t)$ and $\bar f'(t)$.
	Both the directional Hessian and $\Box_n\bar f$ are
	unchanged when we add $\lambda t$ to $\bar f$. Imposing
	the same invariance on the field forces the coefficient
	of $\bar f'(t)$ to be $-t$ times that of $\bar f(t)$.
	Thus the field has the form $(\A_1\bar f)(t)Z_E$.
	
	The term $s^2\bar f''(t)$ suggests starting with a
	quadratic potential in $t$ and $s$ and allowing for a
	divergence-free rotation. We set
	\begin{align*}
		Q_E&=at^2+(b+d)ts+es^2,\\
		Z_E&=\frac12\nabla_E Q_E
		+\frac{b-d}{2}(s\nabla_E t-t\nabla_E s)\\
		&=(at+bs)\nabla_E t+(dt+es)\nabla_E s,
	\end{align*}
	where $a,b,d,e$ are continuous functions of $E$.
	
	To ensure cancellation of the boundary terms as in
	Lemma~\ref{lem:weak-boundary-cancellation}, we call the
	family \emph{compatible} if, for every $(n-2)$-dimensional
	subspace $F$ and $v\in F\cap\Sp^{n-1}$, the map
	\[
	\eta\longmapsto\ip{Z_{F\oplus\R\eta}(v)}{\eta},
	\qquad \eta\in F^\perp\cap\Sp^{n-1},
	\]
	is the restriction of a linear functional.
	
	\begin{proposition}\label{prop:unique-tangential-field}
		Within this ansatz, there is a unique compatible
		family with $Q_E\geq0$ satisfying
		\begin{equation}\label{eq:vector-field-ansatz}
			\ip{\xi}{D^2f^v(u)\xi}
			=\operatorname{div}_E\bigl((\A_1\bar f)(t)Z_E\bigr)
			+(n-1)Q_E(\Box_n\bar f)(t)
		\end{equation}
		for every smooth profile $\bar f$ and $|t|<1$.
		It is given by
		\[
		Z_E=(s+t\ip{u_E}{\xi_E})\nabla_E s
		+t\norm{\xi_{E^\perp}}^2\nabla_E t.
		\]
	\end{proposition}
	
	\begin{proof}
		Since $(\A_1\bar f)'(t)=-t\bar f''(t)$, the product
		rule gives
		\[
		\operatorname{div}_E\bigl((\A_1\bar f)(t)Z_E\bigr)
		=(\A_1\bar f)(t)\operatorname{div}_E Z_E
		-t\bar f''(t)\ip{\nabla_E t}{Z_E}.
		\]
		Comparing coefficients in \eqref{eq:vector-field-ansatz}
		therefore yields
		\begin{align*}
			\operatorname{div}_E Z_E&=1-(n-1)Q_E,\\
			t\ip{\nabla_E t}{Z_E}&=(1-t^2)Q_E-s^2.
		\end{align*}
		Using $\nabla_E t=u_E-tv$ and $\nabla_E s=\xi_E-sv$,
		the second identity becomes
		\begin{align*}
			0={}&(e-1)s^2
			+\bigl(d+b\norm{u_{E^\perp}}^2-e\ip{u_E}{\xi_E}\bigr)st\\
			&+\bigl(a\norm{u_{E^\perp}}^2-d\ip{u_E}{\xi_E}\bigr)t^2.
		\end{align*}
		By homogeneity, this identity holds for all $v\in E$.
		When $u_E,\xi_E$ are linearly independent and $u\notin E$,
		we may compare coefficients and use
		$\ip{u_E}{\xi_E}^2
		=\norm{u_{E^\perp}}^2\norm{\xi_{E^\perp}}^2$,
		since $\dim E^\perp=1$ and $u\perp\xi$. We obtain
		\begin{equation}\label{eq:vector-field-coefficients}
			e=1,\qquad
			d=\ip{u_E}{\xi_E}-b\norm{u_{E^\perp}}^2,\qquad
			a=\norm{\xi_{E^\perp}}^2-b\ip{u_E}{\xi_E}.
		\end{equation}
		These relations extend to all hyperplanes by continuity.
		The first identity holds for every $b$, since
		\[
		\operatorname{div}_E Z_E+(n-1)Q_E
		=a\norm{u_E}^2+(b+d)\ip{u_E}{\xi_E}
		+e\norm{\xi_E}^2=1.
		\]
		
		To determine $b$, choose a hyperplane $E_0$ containing
		$u$ and $\xi$. Then $Q_{E_0}=s^2+b(E_0)st$, so
		nonnegativity on the circle $t^2+s^2=1$ forces $b(E_0)=0$.
		Compatibility now allows us to pass from $E_0$ to
		any other hyperplane.
		
		Indeed, consider the dense set of hyperplanes $E=\nu^\perp$
		with $\nu\in\Sp^{n-1}$, $\ip{u}{\nu}\ne0$ and $\nu\notin E_0$.
		Put $F=E\cap E_0$ and choose a unit vector
		$v=tu+s\xi\in F$. Such a vector exists since
		$\operatorname{span}\{u,\xi\}\subseteq E_0$, and $s\ne0$
		since $u\notin E$. For each unit vector $\eta\in F^\perp$,
		write $E_\eta=F\oplus\R\eta$. As $v\in F$, we have
		\[
		tu_{E_\eta^\perp}+s\xi_{E_\eta^\perp}=0,
		\qquad t\ip{u}{\eta}+s\ip{\xi}{\eta}=0.
		\]
		The first relation and \eqref{eq:vector-field-coefficients}
		give $sa(E_\eta)=td(E_\eta)$. The second then yields
		\[
		\ip{Z_{E_\eta}(v)}{\eta}
		=\bigl(sb(E_\eta)-t\bigr)\ip{u}{\eta}.
		\]
		By compatibility, this is a linear functional of $\eta$
		vanishing on $F^\perp\cap u^\perp$, hence a multiple
		of $\ip{u}{\eta}$. Taking $E_\eta=E_0$ gives the multiple
		$-t$, since $u\in E_0\setminus F$ and $b(E_0)=0$.
		For $E_\eta=E$ we still have $\ip{u}{\eta}\ne0$, since
		$u_E=u-\ip{u}{\nu}\nu\notin E_0$. Thus $b(E)=0$,
		and continuity gives $b\equiv0$.
		
		Conversely, setting $b=0$ in
		\eqref{eq:vector-field-coefficients} gives the stated
		field and
		\[
		Q_E=s^2+st\ip{u_E}{\xi_E}
		+t^2\norm{\xi_{E^\perp}}^2\geq0,
		\]
		since $|\ip{u_E}{\xi_E}|\leq\norm{\xi_{E^\perp}}$.
		Compatibility follows from the conormal calculation
		in the proof of Lemma~\ref{lem:weak-boundary-cancellation}.
	\end{proof}
	
	To see why the rotational term is needed, suppose we
	restrict the ansatz to gradients. Imposing $b=d$ in
	\eqref{eq:vector-field-coefficients} gives
	\[
	b=\frac{\ip{u_E}{\xi_E}}{1+\norm{u_{E^\perp}}^2},
	\qquad
	Q_E=\frac{s^2+\norm{su_{E^\perp}-t\xi_{E^\perp}}^2}
	{1+\norm{u_{E^\perp}}^2}.
	\]
	Thus $\frac12\nabla_E Q_E$ satisfies the local identity
	\eqref{eq:vector-field-ansatz} with $Q_E\geq0$.
	Since $b$ is generally nonzero, this family fails
	the compatibility condition.
	
	In the smooth setting of Section~\ref{subsec:smooth-convex-bodies},
	there are no cell boundaries across which fluxes must cancel.
	It is therefore tempting to think that the local identity
	alone suffices. One must still express the weighted sum of
	the local divergences as the divergence of a single field
	on the sphere. The cofactor representation in
	Lemma~\ref{lem:smooth-divergence-decomposition} achieves
	this and already entails compatibility. Indeed, for
	$v\in F\cap\Sp^{n-1}$, $E=F\oplus\R\eta$ and tangent
	vectors $V,W$ at $v$ independent of the unit vector
	$\eta\in F^\perp$, we have
	\[
	\ip{P_E V+N_E P_E W}{\eta}
	=\ip{V+(\tr D_F^2q)W-D^2q(P_F W)}{\eta}.
	\]
	The two terms involving
	$\ip{D^2q\,\eta}{\eta}\ip{W}{\eta}$ cancel, leaving a
	linear functional of $\eta$. Thus the gradient field
	above also fails to admit this cofactor representation.
	
	Finally, consider the correction for $c\ne0$. Replacing
	$(\Box_n\bar f)(t)$ by $(\Box_n\bar f)(t)-ct$ in
	\eqref{eq:vector-field-ansatz} leaves the term $(n-1)ctQ_E$.
	Since area measures are centered, it suffices to write
	this term as a divergence up to a constant multiple of $t$.
	Using $\frac12\Delta_E Q_E=\operatorname{div}_E Z_E
	=1-(n-1)Q_E$ and $\Delta_E t=-(n-2)t$, Green's identity
	gives
	\begin{align*}
		\operatorname{div}_E(Q_E\nabla_E t-t\nabla_E Q_E)
		&=Q_E\Delta_E t-t\Delta_E Q_E\\
		&=ntQ_E-2t.
	\end{align*}
	Expanding the field on the left gives
	\[
	Q_E\nabla_E t-t\nabla_E Q_E
	=s(s\nabla_E t-t\nabla_E s)-tZ_E=X_E-tZ_E.
	\]
	Thus the correction to $(\A_1\bar f)(t)Z_E$ is
	$\frac{(n-1)c}{n}(X_E-tZ_E)$.
	
	Proposition~\ref{prop:unique-tangential-field} determines
	$Z_E$ uniquely within our ansatz in degree one. Somewhat
	miraculously, the very same formulas for $Z_E$ and $X_E$
	work in every degree $1\leq j\leq n-2$. One need only
	replace $n-1$ by $\dim E=n-j$ in the correction coefficient
	to obtain~\eqref{eq:weak-corrected-vector-field}.
	The calculations in Lemmas~\ref{lem:weak-local-divergence-identity}
	and~\ref{lem:weak-boundary-cancellation} show that the
	resulting field satisfies the required local divergence
	inequality and that the boundary terms still cancel.

    \section*{Acknowledgements}

    We want to thank Franz Schuster for presenting us with the problem of classifying generating functions of Minkowski valuations and for continuously encouraging us to work on it.
    The first author was supported by the Deutsche Forschungsgemeinschaft
    (DFG, German Research Foundation), project
    \href{https://gepris.dfg.de/gepris/projekt/520350299}{520350299}. The second author was supported by
    the Austrian Science Fund (FWF), ESPRIT grant
    \href{https://doi.org/10.55776/ESP236}{10.55776/ESP236}
    and by grant PID2025-169631NB-I00 (\emph{Análisis Convexo}),
    funded by the Spanish Ministry of Science, Innovation and Universities
    and the State Research Agency (MICIU/AEI/10.13039/501100011033).
  
    \section*{Disclosure of AI assistance}

   The authors made broad use of large language models throughout this research, for mathematical exploration, the discovery, development, and verification of proofs, literature searches, and manuscript preparation.
	
	\begingroup
	\small
	\raggedright
	\let\savedthebibliography\thebibliography
	\renewcommand{\thebibliography}[1]{%
		\savedthebibliography{#1}%
		\addcontentsline{toc}{section}{\refname}%
		\setlength{\itemsep}{2pt}%
		\setlength{\parsep}{0pt}}
	\bibliographystyle{amsplain}
	
	\bibliography{references}
	\endgroup
	
\end{document}